\documentclass[11pt]{article}
\usepackage[margin=1in]{geometry}
\usepackage{amsmath,amssymb,amsthm,mathtools,booktabs,mathrsfs}
\usepackage{empheq}
\usepackage[T1]{fontenc}
\usepackage{lmodern,microtype,xcolor,xurl,needspace}
\usepackage{float,tikz}
\usetikzlibrary{arrows.meta}
\tikzset{
  interpolation box/.style={draw=black!55, fill=black!3, rounded corners=2pt,
    align=center, minimum height=1.52cm, inner xsep=5pt, inner ysep=3pt, font=\small},
  interpolation arrow/.style={-{Stealth[length=6pt,width=5.5pt]}, line width=0.8pt,
    shorten <=2pt, shorten >=2pt}
}
\usepackage[normalem]{ulem} 

\usepackage[colorlinks=true,linkcolor=blue!55!black,urlcolor=blue!55!black,citecolor=blue!55!black]{hyperref}

\newtheorem{theorem}{Theorem}[section]
\newtheorem{lemma}[theorem]{Lemma}
\newtheorem{proposition}[theorem]{Proposition}
\newtheorem{corollary}[theorem]{Corollary}
\theoremstyle{definition}
\newtheorem{definition}[theorem]{Definition}
\AddToHook{env/definition/begin}{%
  \pushQED{\qed}%
}
\AddToHook{env/definition/end}{\popQED}
\theoremstyle{remark}
\newtheorem{remark}[theorem]{Remark}
\AddToHook{env/remark/begin}{%
  \pushQED{\qed}%
}
\AddToHook{env/remark/end}{\popQED}
\newtheorem{example}[theorem]{Example}
\AddToHook{env/example/begin}{%
  \pushQED{\qed}%
}
\AddToHook{env/example/end}{\popQED}
\newcommand{\R}{\mathbb R}
\newcommand{\E}{\mathbb E}
\newcommand{\F}{\mathcal F}
\newcommand{\K}{\mathcal K}
\newcommand{\ip}[2]{\langle #1,#2\rangle}
\newcommand{\norm}[1]{\lVert #1\rVert}

\title{Stochastic Interpolation 
via a Polynomial-Size Semidefinite Program}
\author{%
Hao Hu\thanks{School of Mathematical and Statistical Sciences,
Clemson University, O-110 Martin Hall, 220 Parkway Drive,
Clemson, SC 29634, USA.
Email: \href{mailto:hhu2@clemson.edu}{\nolinkurl{hhu2@clemson.edu}}.}
\and
Yuyuan Ouyang\thanks{School of Mathematical and Statistical Sciences,
Clemson University, O-110 Martin Hall, 220 Parkway Drive,
Clemson, SC 29634, USA.
Email: \href{mailto:yuyuano@clemson.edu}{\nolinkurl{yuyuano@clemson.edu}}.}}
\hypersetup{%
  pdftitle={Stochastic Interpolation via a Polynomial-Size Semidefinite Program},
  pdfauthor={Hao Hu and Yuyuan Ouyang}}
\date{\today}

\begin{document}
\maketitle

\begin{abstract}
\begingroup
Stochastic interpolation asks whether prescribed expected function values
and moments are realizable, that is, whether they can arise from one
deterministic function and a stochastic oracle. The oracle uses one measurable map
and fresh independent samples whose distributions may vary from call to call.
At each query, the oracle returns the true gradient plus a random error.
This error has mean zero, and its expected squared norm is bounded by a
constant plus a multiple of the squared gradient norm.

For smooth convex or strongly convex functions, we characterize the closure
of the set of realizable expected function values and moments over all finite
dimensions by a polynomial-size semidefinite program (SDP). For $N$ oracle calls, the SDP uses
$N+1$ positive semidefinite matrix variables, the largest of order $2N+2$,
and $O(N^3)$ scalar inequalities.
For every feasible solution of the SDP and every positive tolerance, there is
an instance that satisfies the function and oracle assumptions exactly and
matches all the corresponding expected function values and moments within
that tolerance.

The interpolation SDP provides a framework for studying stochastic first-order
methods by incorporating their update equations. We illustrate this approach
with stochastic gradient descent with deterministic stepsizes. For this method,
the resulting SDP gives the exact worst-case expected final objective gap
under the same fixed oracle model.
\par\endgroup
\end{abstract}


\begingroup
\small
\tableofcontents
\endgroup
\clearpage

\begingroup
\section{Introduction}\label{sec:introduction}
The performance estimation problem (PEP) seeks the worst-case
performance of an optimization method over a specified class of
functions and iterates~\cite{DT}. A central ingredient is interpolation: deciding
whether prescribed points, gradients, and function values can come
from one function in the chosen class. For smooth convex and strongly
convex functions, finite interpolation is characterized by inequalities
involving function values and inner products~\cite{THG}. For fixed
linear span methods, combining these inequalities with the update
equations gives an exact formulation as a semidefinite program (SDP)
when the dimension is unrestricted.

Suppose a method uses a noisy gradient to choose its next query point.
Even from the same starting point, two runs can receive different gradient
estimates and visit different points. Both runs are still minimizing the
same function. The stochastic interpolation question is whether one objective
function and one noisy gradient oracle can give rise to the prescribed
averages across runs, such as the expected function value at each query.
A natural first attempt is to take expectations in the deterministic
interpolation inequalities. The resulting inequalities can hold even when
no single function interpolates the points, true gradients, and values
across all runs~\cite[Section~3.2, Remark~1]{RCH5}.
To see the difficulty even in a finite setting, suppose we start
from a fixed point and each oracle call has $b\ge2$ possible outcomes.
The possible runs form a scenario tree, and we can require one function to
interpolate the data at every pair of
nodes, including nodes on distinct branches.
After $N$ calls, however, the tree has $b^N$ leaves, so writing
the interpolation conditions node by node gives an SDP of exponential size.
Can we characterize the data
that can arise from one objective function and one noisy gradient oracle using an SDP whose
size grows only polynomially in $N$?

Consider $N$ calls to a noisy gradient oracle for an objective $f$,
and let $x_d$ be the query point after $d$ calls. The prescribed data include
expected function values, moments of the gradient errors such as their
expected squared norms, and expected inner products involving query points
and gradients
(Definition~\ref{def:prescribed-data}).
For example, let $\mathcal A_\ell$ denote the information available
after the first $\ell$ calls. Consider the conditional means of the point
$x_d$ and the gradient $\nabla f(x_{d'})$ given this information. One
prescribed moment is the expected inner product of these two means
\[
 \E\!\left\langle
   \E[x_d\mid\mathcal A_\ell],
   \E[\nabla f(x_{d'})\mid\mathcal A_\ell]
 \right\rangle,
 \qquad 0\le\ell\le\min(d,d').
\]
Fix the history after the first $\ell$ calls. Given that history, average
the point $x_d$ and the gradient $\nabla f(x_{d'})$ separately, then take
the inner product of the two averages. The outer expectation averages that
scalar over the possible histories.

The objective $f$ is deterministic and $\mu$-strongly convex with an
$L$-Lipschitz gradient, where $0\le\mu<L$.
We study what we call the \emph{fixed oracle model}
(Definition~\ref{def:oracle-realization}), in which the same measurable map
$G(x,\xi)$ supplies the gradient estimate at every query. At call $k$, the sample
$\xi_k$ is independent of all preceding samples and of the private
randomness used to select queries; its distribution may depend on $k$.
For every fixed query $x$, the oracle response has mean $\nabla f(x)$
and error second moment at most
$\sigma_k^2+\eta_k^2\norm{\nabla f(x)}^2$, where $\sigma_k$ and $\eta_k$ are prescribed nonnegative noise parameters.

\subsection{Main result and proof approach}
Our main result gives a polynomial-size semidefinite program that
characterizes
which prescribed expected function values and moments can be
approximated arbitrarily closely under the fixed
oracle model. The resulting characterization provides a framework for studying the
worst-case performance of stochastic first-order methods. We
illustrate this framework with
stochastic gradient descent (SGD) with deterministic stepsizes.

To state the interpolation result precisely, let $\mathscr R$ denote the set of expected function values and moments exactly realizable under
the fixed oracle model (Definition~\ref{def:realizability}(\ref{item:exact-realizability})).
The invertible change of coordinates in \eqref{eq:momentmap} represents
the moments by matrix variables and leaves the expected function values
unchanged. Let $\K$ denote the feasible set of the interpolation SDP \eqref{eq:commonconditions}. In these coordinates,
Theorem~\ref{thm:interpolation} gives
\[
 \overline{\mathscr R}=\K.
\]
For every feasible solution and every positive tolerance, one fixed-oracle
instance matches all the corresponding expected function
values and moments within that tolerance (Definition~\ref{def:realizability}(\ref{item:approximate-realizability})).
The function and oracle
assumptions hold exactly. The dimension, function,
and oracle may depend on the tolerance. The SDP uses $N+1$ positive
semidefinite matrix variables, the largest of order $2N+2$, with
$O(N^3)$ scalar variables and scalar inequalities.

We outline the proof of $\overline{\mathscr R}=\K$ by considering each inclusion in turn.
\begin{enumerate}
\item \textbf{Necessity} ($\overline{\mathscr R}\subseteq\K$).
Start with a fixed-oracle instance.
To form its SDP matrices, we compare the conditional means of the query points, gradients,
and errors before and after each oracle call.
The matrix for that call records the expected inner products
of these differences
(Definition~\ref{def:block-representation}).
Together with the matrix for the initial information, these matrices
determine the prescribed moments. Because the data come from one function, we can derive an interpolation
inequality for conditional means (Lemma~\ref{lem:twoaverages}). Taking
expectations gives linear
interpolation inequalities for the matrices
and expected function values. Together with the constraints
from the matrix construction and the noise assumptions, these inequalities
define the feasible set $\K$ in \eqref{eq:commonconditions}. Every fixed-oracle
instance satisfies these conditions, and since $\K$ is closed, it also contains
all limits of such data.

\item \textbf{Sufficiency} ($\K\subseteq\overline{\mathscr R}$).
Fix a feasible solution $z\in\K$ of the interpolation SDP
\eqref{eq:commonconditions}. We seek a fixed-oracle instance whose expected
function values and moments approximate those prescribed by $z$. We first ask
which data can be realized exactly on a tree with $b$
equally likely outcomes at each call
(Definition~\ref{def:tree-realization}).
Although the tree has $b^N$ leaves, we can describe its data using the
same matrix variables as in the original SDP. For fixed $b$, we need one
additional family of inequalities, the branching inequalities. They account
for pairs of paths that share a history and then choose different children. The resulting SDP \eqref{eq:reducedsdp} characterizes exactly the data realizable on a
uniform $b$-ary tree (Theorem~\ref{thm:finite}).
We can therefore increase the number of branches without enlarging the SDP.

The given $z$ may fail the branching
inequalities for a fixed $b$. By choosing $b$ large enough, we can adjust
its matrices to satisfy those inequalities while keeping the expected
function values fixed and changing each prescribed moment by arbitrarily
little. The tree then realizes the adjusted data exactly.
This tree satisfies the history-dependent noise model, but two histories
that reach the same query at the same call may prescribe different noise laws.
A fixed oracle must use the same law at that query. By perturbing the query
points slightly, we make them distinguishable to one fixed oracle, with an
arbitrarily small further change in the data. We thus obtain a fixed-oracle
instance whose expected function values and moments are as close as desired
to those prescribed by $z$.
\end{enumerate}

The SGD application adds linear constraints on the same variables to enforce
the updates. The resulting SDP gives an upper bound on the worst-case expected
final objective gap. Fix any feasible solution of this SDP with objective value $f_N$.
The tree approximating its moments has value $f_N$ at every leaf, but its
points may satisfy the SGD updates only approximately. We construct a fixed
oracle that uses the normalized noise vectors of the nearest tree node at
the current depth. As the branching factor grows, the distance from the
final iterate to the nearest leaf point tends to zero, so the expected final
gap approaches $f_N$. Taking the supremum over feasible solutions gives the
matching lower bound (Theorem~\ref{thm:sgd-application}).

\subsection{Related work}
Drori and Teboulle~\cite{DT} introduced performance estimation for
first-order methods. Taylor, Hendrickx, and Glineur~\cite{THG} gave
necessary and sufficient smooth strongly convex interpolation
conditions and constructive exact SDP formulations. Their finite
interpolation theorem provides the common function in our
reconstructions. Taylor and Bach~\cite{TB} combine interpolation,
semidefinite programming, and potential functions to analyze stochastic
first-order methods. Bai, Zeng, and Zhou~\cite[Section~2]{BZZ} formulate
a two-step finite-support stochastic PEP whose Gram matrix has order
$1+b+b^2$ when each call has $b$ possible outcomes.

Grimmer and Shen~\cite[Theorem~1.1]{GS} obtain a closed-form exact
worst-case final-iterate bound for stochastic gradient descent on smooth
convex functions, under conditionally mean-zero noise with a constant
additive variance bound. Their bound is attained in dimension at least
$N+1$ when each stepsize lies in $[0,1.5/L]$. Their curvature and noise parameters correspond to $\mu=0$, $\eta_k=0$, and constant $\sigma_k$ in our formulation. Our application gives an SDP for the worst-case expected final gap
of SGD and also covers strongly convex objectives and error bounds
$\sigma_k^2+\eta_k^2\norm{\nabla f(x)}^2$ whose coefficients may vary with the call.

Rubbens, Colla, and Hendrickx~\cite[Section~3]{RCH5} formulate stochastic
PEP relaxations in expected function values and expected Gram entries.
Their assumptions include conditional mean-zero noise and a variance
model covering several stochastic optimization settings. They identify
losses caused by averaging constraints and by failing to enforce one
common function across realizations. For the function class and noise
bounds considered here, we additionally retain inner products of
conditional expectations at every information level. For these data, Theorem~\ref{thm:interpolation} gives a polynomial-size SDP.
Its proof constructs fixed-oracle instances whose data approximate those
of any feasible solution to arbitrary accuracy.

The earlier version~\cite[Sections~3.3--3.5, Theorem~3.19]{RCH1}
introduces correlated copies and states an exactness result using
$2^N$ realizations. Its distribution assumptions impose unconditional
mean zero and pairwise noise orthogonality, in addition to variance
conditions, whereas our fixed oracle assumptions imply the conditional mean-zero and second-moment bounds in
\eqref{eq:noise}. That exactness theorem is absent from version~5.
We obtain exact interpolation on finite uniform trees and approximate
interpolation under the fixed oracle model.

Semidefinite methods also arise from control-theoretic analyses of
stochastic optimization. Hu, Seiler, and Rantzer~\cite{HSR} use jump
system models and quadratic constraints to certify convergence rates
of finite-sum methods, with symmetry reducing the matrix inequalities.
Gramlich, Scherer, and Ebenbauer~\cite{GSE} develop integral quadratic
constraints for mini-batch gradients and use SDPs for convergence-rate
certification, noise bounds, and algorithm synthesis. These approaches
provide convergence certificates for their respective models. The
interpolation question addressed here is whether one function and one
fixed oracle can reproduce all prescribed values and moments to arbitrary
accuracy.

Symmetry reduction in semidefinite programming is
established~\cite{Vallentin}. Colla and Hendrickx~\cite{CH} exploit
agent symmetries in performance estimation for distributed optimization,
and Gribling and Polak~\cite{GP} use wreath-product symmetry in
semidefinite optimization. Hicks, Speed, Yassin, and Russell~\cite{Hicks}
decompose covariance matrices on binary lineage trees into blocks
indexed by depth. Our SDP likewise uses one matrix block for each
depth of the tree, where depth counts the oracle calls made so far. Our interpolation results also require the conditional noise
constraints, a common-function reconstruction, and recovery of the
prescribed moments.

\subsection{Organization}
Section~\ref{sec:data} formulates the stochastic interpolation problem for
the fixed oracle model. Section~\ref{sec:general} formulates the SDP and proves that every
fixed-oracle instance gives a feasible solution.
Section~\ref{sec:reduction} characterizes the data realizable exactly on a
uniform finite tree with a given branching factor.
Section~\ref{sec:comparison} uses these trees to construct fixed-oracle
instances that approximate the data of every feasible solution.
Section~\ref{sec:sgd-application} applies the interpolation SDP to SGD
under the fixed oracle model.
\par\endgroup

\section{The stochastic interpolation problem}\label{sec:data}

We prescribe expected function values and moments and ask whether
one function and one fixed stochastic oracle can reproduce them. We first
specify the function class and the oracle, then define what it means to
match the prescribed data exactly or to arbitrary accuracy.

\subsection{Problem parameters and function class}\label{sec:statement}

Throughout the paper, we fix the number $N$ of oracle calls,
the curvature parameters $\mu,L$, and the
noise parameters $(\sigma_k,\eta_k)_{k=0}^{N-1}$, with
\begin{equation}\label{eq:problem-parameters}
 N\in\{1,2,\ldots\},\qquad 0\le\mu<L,\qquad
 \sigma_k,\eta_k\ge0\quad(0\le k<N).
\end{equation}
We call these the \emph{problem parameters} and write $M=L-\mu>0$.

Each instance has a deterministic differentiable objective
$f:\mathbb R^n\to\mathbb R$, where the dimension $n\ge1$ may vary across
instances. We require $f$ to be $\mu$-strongly convex and to have an
$L$-Lipschitz gradient. Thus, for all $x,y\in\mathbb R^n$,
\[
\begin{aligned}
 f(y)&\geq f(x)+\langle\nabla f(x),y-x\rangle
              +\tfrac{\mu}{2}\|y-x\|^2,\\[3pt]
 \|\nabla f(y)-\nabla f(x)\|&\leq L\|y-x\|.
\end{aligned}
\]
We write $\F_{\mu,L}$ for the class of such functions.

\subsection{The fixed oracle model for interpolation}\label{sec:admissible-queries}\label{sec:adapted-data}
The interpolation problem requires one fixed oracle to supply the gradient
estimates at all $N$ calls. At call $k$, the query $x_k$ may depend on
earlier outcomes. After the last call, we assess the objective at a
terminal point $x_N$.

\begin{definition}[Fixed oracle model]\label{def:oracle-realization}
An instance of this model consists of the following objects.
\begin{enumerate}
\item \emph{Function and oracle.}
A finite dimension $n\ge1$, a deterministic function $f\in\F_{\mu,L}$
on $\R^n$, a measurable sample space $\Xi$, a probability distribution
$\mathsf P_k$ on $\Xi$ for each call $0\le k<N$, and one measurable map
$G:\R^n\times\Xi\to\R^n$. For every $0\le k<N$ and every $x\in\R^n$,
the gradient estimate $G(x,\xi)$ satisfies
\begin{equation}\label{eq:oracle-moments}
\begin{aligned}
 \E_{\xi\sim\mathsf P_k}[G(x,\xi)]&=\nabla f(x),\\
 \E_{\xi\sim\mathsf P_k}\bigl[\norm{G(x,\xi)-\nabla f(x)}^2\bigr]
 &\le\sigma_k^2+\eta_k^2\norm{\nabla f(x)}^2.
\end{aligned}
\end{equation}
\item \emph{Probability space and information.}
A probability space $(\Omega,\mathcal A,\mathbb P)$ carrying a random seed
$\zeta$ and samples $\xi_k\sim\mathsf P_k$, $0\le k<N$, all mutually
independent. The information available after $d$ calls is
\begin{equation}\label{eq:oracle-history}
 \mathcal A_0=\sigma(\zeta),\qquad
 \mathcal A_d=\sigma(\zeta,\xi_0,\ldots,\xi_{d-1})\quad(1\le d\le N).
\end{equation}
\item \emph{Queries.}
Random points $x_0,\ldots,x_N$ in $\R^n$ on this probability space
with $\E\norm{x_d}^2<\infty$ for each $d$.
Each $x_d$ is $\mathcal A_d$-measurable, meaning that
the seed $\zeta$ and the first $d$ samples $\xi_0,\ldots,\xi_{d-1}$
determine $x_d$. At call $k<N$,
the oracle returns $G(x_k,\xi_k)$.\qedhere
\end{enumerate}
\end{definition}

Our interpolation theorem concerns the fixed oracle model of
Definition~\ref{def:oracle-realization}. For its proof, we introduce an
auxiliary model that retains the conditional mean-zero and second-moment
requirements on the gradient error. It allows two histories that reach
the same point at the same call to have different error distributions.
This freedom lets us construct finite trees with a separate error
distribution at each node. We then use these trees to build fixed-oracle
instances that approximate the prescribed data to arbitrary accuracy.

\begin{definition}[History-dependent noise model]\label{def:adapted-data}
An instance of this model consists of the following objects.
\begin{enumerate}
\item \emph{Function.}
A finite dimension $n\ge1$ and a deterministic function $f\in\F_{\mu,L}$
on $\R^n$.
\item \emph{Probability space and information.}
A probability space $(\Omega,\mathcal A,\mathbb P)$ with an increasing
sequence of sigma-algebras
$\mathcal A_0\subseteq\cdots\subseteq\mathcal A_N\subseteq\mathcal A$,
where $\mathcal A_d$ records the information available after $d$ calls.
\item \emph{Queries and errors.}
Random points $x_0,\ldots,x_N$ in $\R^n$ on this probability space
with $\E\norm{x_d}^2<\infty$ for each $d$.
Each $x_d$ is $\mathcal A_d$-measurable. For $0\le d\le N$, let
$g_d=\nabla f(x_d)$ denote the true gradient at $x_d$.
At call $k<N$, the gradient estimate is $g_k+\varepsilon_k$,
where $\varepsilon_k\in\R^n$ is $\mathcal A_{k+1}$-measurable. Given the
information available before this call, the error satisfies
\begin{equation}\label{eq:noise}
 \E[\varepsilon_k\mid\mathcal A_k]=0,\qquad
 \E[\norm{\varepsilon_k}^2\mid\mathcal A_k]
 \le\sigma_k^2+\eta_k^2\norm{g_k}^2
 \quad\text{almost surely}.
\end{equation}
\end{enumerate}
We call an instance of the history-dependent noise model a \emph{stochastic instance}.
\end{definition}

Every instance of the fixed oracle model induces an instance of the
history-dependent noise model. To verify this, keep the objective, queries,
and information of the fixed oracle instance and take its gradient errors
$\varepsilon_k=G(x_k,\xi_k)-\nabla f(x_k)$.
Given $\mathcal A_k$, the query $x_k$ is determined and the fresh sample
$\xi_k$ still has law $\mathsf P_k$. Applying \eqref{eq:oracle-moments}
at this query gives \eqref{eq:noise}. Once $\xi_k$ is drawn,
$x_k$ and $\xi_k$ together determine the error, so $\varepsilon_k$ is
$\mathcal A_{k+1}$-measurable.

For either model and any integrable scalar, vector, or matrix $Y$, write
\begin{equation}\label{eq:conditional-average}
 \E_\ell[Y]=\E[Y\mid\mathcal A_\ell],\qquad 0\le\ell\le N,
\end{equation}
with conditional expectations taken entry by entry. This averages over
the uncertainty remaining after
$\ell$ calls. For $\ell\ge d$, both $x_d$ and $g_d$ are already determined,
so $\E_\ell[x_d]=x_d$ and $\E_\ell[g_d]=g_d$. In the fixed oracle model,
$\mathcal A_0=\sigma(\zeta)$ allows private randomness in choosing $x_0$.
If the seed is constant, $\E_0[Y]=\E Y$.

\subsection{Prescribed interpolation data and stochastic realizability}
We first specify the target expected function values and moments.
For example, $m^{xg}_{d,d'\mid\ell}$ prescribes the expected inner product
of two conditional means, one for the point at iteration $d$ and one for the
gradient at iteration $d'$, both given the information available after $\ell$ calls.

\begingroup
\begin{definition}[Prescribed interpolation data]\label{def:prescribed-data}
For a fixed horizon $N$, the prescribed interpolation data consist of
real numbers $f_0,\ldots,f_N$ for the expected function values and the
following real numbers for the moments:
\[
\begin{aligned}
 &m^{xx}_{d,d'\mid\ell},\ m^{xg}_{d,d'\mid\ell},\ m^{gg}_{d,d'\mid\ell}
 &&(0\le d,d'\le N,\ 0\le\ell\le\min(d,d')),\\
 &m_k^{\varepsilon\varepsilon} &&(0\le k<N),\\
 &m_{k,d}^{\varepsilon x},\ m_{k,d}^{\varepsilon g}
 &&(0\le k<d\le N).
\end{aligned}
\]
For each $\ell$, the $xx$ and $gg$ moments must be symmetric in $d$ and $d'$.
\end{definition}
\par\endgroup

Given the data in Definition~\ref{def:prescribed-data}, we now define what
it means for an instance of the fixed oracle model to realize them exactly
or approximately. In the identities below, the left-hand sides are the
prescribed numbers and the right-hand sides are the expectations produced
by that instance.

\begin{definition}[Exact and approximate stochastic realizability]
\label{def:realizability}\leavevmode
\begin{enumerate}
\renewcommand{\theenumi}{\roman{enumi}}
\renewcommand{\labelenumi}{(\theenumi)}
\item \textbf{Exact realizability.}\label{item:exact-realizability}
A list of prescribed interpolation data (Definition~\ref{def:prescribed-data}) is \emph{exactly realizable}
if there exists an instance of the fixed oracle model
(Definition~\ref{def:oracle-realization}) satisfying the following
moment-matching identities.
\begin{subequations}\label{eq:prescribed-data}
For the expected function values,
\begin{equation}\label{eq:prescribed-function-values}
 f_d=\mathbb E[f(x_d)].
\end{equation}
For the moments of conditional expectations of points and gradients,
\begin{equation}\label{eq:prescribed-point-gradient-moments}
\begin{aligned}
 m^{xx}_{d,d'\mid\ell}&=\E\ip{\E_\ell[x_d]}{\E_\ell[x_{d'}]},\\
 m^{xg}_{d,d'\mid\ell}&=\E\ip{\E_\ell[x_d]}{\E_\ell[g_{d'}]},\\
 m^{gg}_{d,d'\mid\ell}&=\E\ip{\E_\ell[g_d]}{\E_\ell[g_{d'}]}.
\end{aligned}
\end{equation}

For the noise moments,
\begin{equation}\label{eq:prescribed-noise-moments}
\begin{aligned}
 m_k^{\varepsilon\varepsilon}
 &=\mathbb E\|\varepsilon_k\|^2,\\
 m_{k,d}^{\varepsilon x}
 &=\mathbb E\langle\varepsilon_k,x_d\rangle,\\
 m_{k,d}^{\varepsilon g}
 &=\mathbb E\langle\varepsilon_k,g_d\rangle.
\end{aligned}
\end{equation}
\end{subequations}
Let $\mathscr R$ denote the set of prescribed lists that are exactly
realizable in some finite dimension $n$.

\item \textbf{Approximate realizability.}\label{item:approximate-realizability}
A prescribed list is \emph{approximately realizable} if, for every
$\delta>0$, there exists an instance of the fixed oracle model whose expected function values
and moments each differ from the corresponding
prescribed coordinates by at most $\delta$. Equivalently, the prescribed
list belongs to $\overline{\mathscr R}$, the closure of $\mathscr R$.
The realizing instance may depend on $\delta$, while the problem
parameters remain fixed.
\end{enumerate}
\end{definition}

To read the $xg$ identity in \eqref{eq:prescribed-point-gradient-moments},
fix the history after $\ell$ calls. Given that history, average $x_d$ and
$g_{d'}$ separately, then take the inner product of the two averages.
The outer expectation averages this inner product over the possible histories.
The $xx$ and $gg$ identities use two points or two gradients in the same way.

In \eqref{eq:prescribed-point-gradient-moments}, it suffices to consider
$\ell\le\min(d,d')$, as prescribed in Definition~\ref{def:prescribed-data}.
After $\min(d,d')$ calls, the earlier vector is already known.
For example, if $d\le d'$ and
$\ell\ge d$, then
\[
 \E\ip{\E_\ell[x_d]}{\E_\ell[g_{d'}]}
 =\E\ip{x_d}{\E_\ell[g_{d'}]}
 =\E\ip{x_d}{g_{d'}}.
\]
Thus this expected inner product is the same for every $\ell\ge d$.
The same argument applies when $d'\le d$ and to the $xx$ and $gg$
moments, so larger conditioning levels require no additional data.

In \eqref{eq:prescribed-noise-moments}, the noise--point and noise--gradient
inner products have zero expectation for $d\le k$. This is why
Definition~\ref{def:prescribed-data} prescribes these moments only for $k<d$.
Indeed, the conditional mean-zero assumption in \eqref{eq:noise} gives
$\E_k[\varepsilon_k]=0$. The points $x_d$ and gradients $g_d$ for
$d\le k$, as well as the earlier errors $\varepsilon_j$ for $j<k$,
are already determined by $\mathcal A_k$. For each such vector $v$,
$\E\ip{v}{\varepsilon_k}=\E\ip{v}{\E_k[\varepsilon_k]}=0$.
These moments therefore require no prescribed coordinates.

The stochastic interpolation problem
studied here asks whether a prescribed list is approximately realizable.
Section~\ref{sec:coordinates} shows how to recover a unique list of matrices
from the prescribed moments. Theorem~\ref{thm:interpolation} proves that
the data are approximately realizable exactly when these matrices and
the expected function values satisfy the interpolation SDP.

\section{Necessary conditions}\label{sec:general}
We derive SDP constraints that the expected function values and moments
of every fixed-oracle instance must satisfy. The proof uses the oracle
assumptions only through the conditional noise bounds \eqref{eq:noise}.
We therefore prove necessity for every instance of the history-dependent
noise model (Definition~\ref{def:adapted-data}), which includes every
fixed-oracle instance. To obtain these constraints, we first show how the deterministic
interpolation inequality behaves under conditional averaging. We then express
the moments in terms of positive semidefinite matrix blocks and write the
interpolation and noise bounds as linear inequalities.

\subsection{Averaging the interpolation inequality}

\subsubsection{The deterministic interpolation inequality}\label{sec:support}
We use the interpolation characterization of Taylor, Hendrickx, and
Glineur~\cite{THG}.

\begin{theorem}[Finite interpolation]\label{thm:finite-interpolation}
Let $I$ be a nonempty finite index set, and let
$(x_i,g_i,f_i)\in\R^n\times\R^n\times\R$ for each $i\in I$.
There exists one function $f\in\F_{\mu,L}$ satisfying
$f(x_i)=f_i$ and $\nabla f(x_i)=g_i$ for every $i\in I$
if and only if, for every ordered pair $i,j\in I$,
\begin{equation}\label{eq:interpolation}
 \mathcal G_{ij}:=
 f_i-f_j-\ip{g_j}{x_i-x_j}
 -\frac\mu2\norm{x_i-x_j}^2
 -\frac{\norm{g_i-g_j-\mu(x_i-x_j)}^2}{2M}\ge0.
\end{equation}
\end{theorem}
We call $\mathcal G_{ij}$ the \emph{interpolation gap}
for the ordered pair $(i,j)$. To prepare for averaging, we rewrite the gap
in coordinates that separate the contributions of the two triples.
For each data triple $(x_i,g_i,f_i)$, define the vectors $p_i,q_i$ and scalars
$r_i,\psi_i,\theta_i$ by
\begin{equation}\label{eq:supportcoordinates}
\begin{aligned}
 q_i&=g_i-\mu x_i,& p_i&=x_i-q_i/M,\\
 r_i&=\frac\mu2\norm{x_i}^2+\frac{\norm{q_i}^2}{2M},&
 \psi_i&=f_i-r_i,\qquad
 \theta_i=\ip{x_i}{g_i}-f_i-r_i.
\end{aligned}
\end{equation}
When the data come from an actual function $f$, we also write
$p(x),q(x),\psi(x),\theta(x)$ for these expressions evaluated at
$(x,\nabla f(x),f(x))$. We use this notation below when taking conditional
expectations of the transformed quantities at random query points.

First, expanding $p_i,q_i$ gives
\[
 \psi_i+\theta_i=\ip{x_i}{g_i}-\mu\norm{x_i}^2
                         -\norm{q_i}^2/M=\ip{p_i}{q_i}.
\]
To transform the gap, put $\alpha_i=f_i-\mu\norm{x_i}^2/2$.
Using
$\norm{x_i}^2-\norm{x_j}^2
=2\ip{x_j}{x_i-x_j}+\norm{x_i-x_j}^2$
and expanding $\norm{q_i-q_j}^2$ yields
\begin{align}
 \mathcal G_{ij}
 &=\alpha_i-\alpha_j-\ip{q_j}{x_i-x_j}
                       -\frac{\norm{q_i-q_j}^2}{2M}\notag\\
 &=\psi_i-\psi_j-\ip{q_j}{x_i-x_j}
                       +\frac{\ip{q_j}{q_i-q_j}}M\notag\\
 &=\psi_i-\psi_j-\ip{q_j}{p_i-p_j}
  =\psi_i+\theta_j-\ip{p_i}{q_j}.
 \label{eq:supportidentity}
\end{align}
In the transformed coordinates, interpolation is therefore equivalent to the inequalities
\begin{equation}\label{eq:supportrows}
 \psi_i+\theta_j\ge\ip{p_i}{q_j}\quad\text{for every }i,j,
\end{equation}
with equality when $i=j$ by the definitions.
In \eqref{eq:supportrows}, $\psi_i$ comes from the first
triple and $\theta_j$ from the second. Only the inner product
$\ip{p_i}{q_j}$ uses both.
This simplifies averaging because we can average the scalar terms separately
and then bound the inner product of the two averaged vectors.

\subsubsection{Convex representation of the transformed data}
The transformed interpolation inequalities \eqref{eq:supportrows} identify each
$q_i$ as a subgradient of one common convex function at $p_i$. The following
elementary construction is the convex-interpolation step used in
\cite[Section~2.3]{THG}. Its conjugate identities will let us apply
convexity to conditional averages.

\begin{lemma}[Convex representation of the transformed data]\label{lem:convex-support}
Let $I$ be a nonempty index set, and let
$p_i,q_i\in\R^n$ and $\psi_i,\theta_i\in\R$ satisfy
\[
 \psi_i+\theta_j\ge\ip{p_i}{q_j}\quad(i,j\in I),\qquad
 \psi_i+\theta_i=\ip{p_i}{q_i}\quad(i\in I).
\]
Define the convex function $\phi$ and its convex conjugate $\phi^*$ by
\begin{equation}\label{eq:convex-support}
 \phi(v)=\sup_{i\in I}\{\ip v{q_i}-\theta_i\},\qquad
 \phi^*(w)=\sup_{v\in\R^n}\{\ip vw-\phi(v)\}.
\end{equation}
Both functions are proper,\footnote{An extended-real-valued function is proper
if it never takes the value $-\infty$ and is finite at least at one point.}
closed and convex, and, for every $i\in I$,
\begin{equation}\label{eq:conjugate-data}
 \phi(p_i)=\psi_i,\qquad
 \phi^*(q_i)=\theta_i,\qquad q_i\in\partial\phi(p_i).
\end{equation}
\end{lemma}
\begin{proof}
The function $\phi$ is a supremum of affine functions, so it is closed
and convex and never equals $-\infty$. At $p_i$, every affine term is
at most $\psi_i$, and the $i$th term equals $\psi_i$. Thus
$\phi(p_i)=\psi_i$, which also proves that $\phi$ is proper.
For every $v\in\R^n$,
\[
 \phi(v)\ge\ip v{q_i}-\theta_i
 =\phi(p_i)+\ip{q_i}{v-p_i}.
\]
This is the subgradient inequality for $q_i\in\partial\phi(p_i)$.
It also gives $\phi^*(q_i)\le\theta_i$, while evaluating the
supremum defining $\phi^*(q_i)$ at $v=p_i$ gives the reverse inequality.
The conjugate is closed and convex as a supremum of affine functions;
it is proper because $\phi$ is finite at $p_i$ and $\phi^*$ is finite
at $q_i$.
\end{proof}

To apply conditional Jensen's inequality, we need the following integrability
result, proved in Appendix~\ref{app:growth-integrability}.

\begin{lemma}[Integrability]\label{lem:supportbounds}
Let $f\in\F_{\mu,L}$, and let $X$ be a random point with $\E\norm X^2<\infty$.
Then the vectors $\nabla f(X),p(X),q(X)$ are square integrable and the
scalars $f(X),\psi(X),\theta(X)$ are integrable.
\end{lemma}

\subsubsection{The inequality for conditional means}
For two random points $X$ and $Y$, we seek a conditional version of
the transformed interpolation inequality \eqref{eq:supportrows}. We show that the inner
product of the conditional means of $p(X)$ and $q(Y)$ is bounded above
by the sum of the conditional means of $\psi(X)$ and $\theta(Y)$.
All four means are taken given the same information.

We use conditional Jensen's inequality in its extended-valued form:
if $h:\R^n\to\R\cup\{+\infty\}$ is proper, closed and convex,
$Y$ is an integrable random vector, and $h(Y)$ is integrable, then
\[
 h\bigl(\E[Y\mid\mathcal A]\bigr)
 \le\E[h(Y)\mid\mathcal A]\quad\text{almost surely}.
\]
Here $\mathcal A$ is any sub-sigma-algebra of the underlying probability
space. This is the standard conditional Jensen inequality; see
\cite[Theorem~8]{PP} for a general convex-integrand formulation.

\begin{lemma}[Interpolation under conditional expectations]\label{lem:twoaverages}
Let $f\in\F_{\mu,L}$ be fixed, and let $p,q,\psi,\theta$ denote its
transformed data defined in \eqref{eq:supportcoordinates}.
Let $X$ and $Y$ be square-integrable $\R^n$-valued random vectors on a
common probability space. Then, for every sub-$\sigma$-algebra $\mathcal A$
of that space,
\begin{equation}\label{eq:twoaverages}
 \E[\psi(X)\mid\mathcal A]+\E[\theta(Y)\mid\mathcal A]
 \ge\ip{\E[p(X)\mid\mathcal A]}{\E[q(Y)\mid\mathcal A]}
 \quad\text{almost surely}.
\end{equation}
\end{lemma}
\begin{proof}
The transformed interpolation inequality \eqref{eq:supportrows} holds for every
pair $x,y\in\R^n$, with equality when $y=x$. Thus the transformed data
of $f$, indexed by all deterministic points $x\in\R^n$, satisfy both
hypotheses of Lemma~\ref{lem:convex-support}.
Define $\phi$ by the construction in Lemma~\ref{lem:convex-support}:
\[
 \phi(v)=\sup_{x\in\R^n}\{\ip v{q(x)}-\theta(x)\}.
\]
The lemma gives
$\phi(p(x))=\psi(x)$ and $\phi^*(q(x))=\theta(x)$ for every $x$.
Lemma~\ref{lem:supportbounds} gives square integrability of $p(X),q(Y)$
and integrability of $\psi(X),\theta(Y)$. The conditional means of $p(X)$
and $q(Y)$ are also square integrable, so their inner product is integrable
by Cauchy--Schwarz. Thus conditional Jensen's
inequality applies to both $\phi(p(X))$ and $\phi^*(q(Y))$, giving
\[
 \begin{aligned}
 \E[\psi(X)\mid\mathcal A]+\E[\theta(Y)\mid\mathcal A]
 &=\E[\phi(p(X))\mid\mathcal A]
   +\E[\phi^*(q(Y))\mid\mathcal A]\\
 &\ge\phi\bigl(\E[p(X)\mid\mathcal A]\bigr)
     +\phi^*\bigl(\E[q(Y)\mid\mathcal A]\bigr)\\
 &\ge\ip{\E[p(X)\mid\mathcal A]}{\E[q(Y)\mid\mathcal A]}
 \quad\text{almost surely}.
 \end{aligned}
\]
The last step is Fenchel's inequality.
\end{proof}

\subsection{Constructing the SDP blocks}\label{sec:extraction}
Fix a stochastic instance.
Lemma~\ref{lem:supportbounds} gives square integrability of the gradients
and integrability of the function values. Taking expectations in
\eqref{eq:noise} also gives
$\E\norm{\varepsilon_k}^2\le\sigma_k^2+\eta_k^2\E\norm{g_k}^2<\infty$.
Thus all the vectors used below are square integrable.
Collect the points, gradients, and noises into the
\emph{instance matrix}
\begin{equation}\label{eq:trajectorymatrix}
 Z=[x_0\mid\cdots\mid x_N\mid g_0\mid\cdots\mid g_N
          \mid \varepsilon_0\mid\cdots\mid \varepsilon_{N-1}]
       \in\R^{n\times(3N+2)}.
\end{equation}
Use uppercase symbols as formal column labels. Their ordered list is
\begin{equation}\label{eq:coefficientspace}
 J=(X_0,\ldots,X_N,G_0,\ldots,G_N,E_0,\ldots,E_{N-1}).
\end{equation}
For example, $X_i$ is the fixed label of the column containing the random
iterate $x_i$. In the coefficient space $\R^J$, let $e_a$ denote the
standard basis vector indexed by $a\in J$. Then $Ze_{X_i}=x_i$.
Similarly, $Ze_{G_d}=g_d$ and $Ze_{E_k}=\varepsilon_k$, the noise at call $k$.
Every column of $Z$ is
$\mathcal A_N$-measurable, while earlier information may leave later
points, gradients, and noises undetermined.

\paragraph{Conditional expectations and increments.}
After $r<d$ calls, the conditional mean of the future gradient $g_d$ is
$\E_r[g_d]$. Given the next observation, its conditional mean is $\E_{r+1}[g_d]$.
The difference $\E_{r+1}[g_d]-\E_r[g_d]$ is the increment at level $r+1$.
For a square-integrable random vector or matrix $A$ that is
$\mathcal A_N$-measurable, define
\begin{equation}\label{eq:increments}
 \Delta_0 A=\E_0[A],\qquad
 \Delta_r A=\E_r[A]-\E_{r-1}[A]\quad(1\le r\le N).
\end{equation}
The level-zero term retains conditioning on the initial information:
$\Delta_0A=\E[A\mid\mathcal A_0]$. It equals $\E A$ when
$\mathcal A_0$ is trivial. Telescoping gives
\[
 \E_\ell[A]=\sum_{r=0}^{\ell}\Delta_r A,\qquad
 A=\E_N[A]=\sum_{r=0}^N\Delta_r A.
\]

Conditional Jensen's inequality and the tower property give
$\E\bigl[\norm{\E_r[A]}^2\bigr]\le\E\bigl[\norm A^2\bigr]$, so every increment is square
integrable. The following standard orthogonality property makes the
cross terms vanish when we average Gram products of these increments.

\begin{lemma}[Orthogonality of increments of conditional expectations]\label{lem:orthincrements}
Let $A,B$ be square-integrable, $\mathcal A_N$-measurable random vectors
on the same probability space, with values in $\R^n$. For the increments
in \eqref{eq:increments} and every $0\le r<s\le N$,
\[
 \E\ip{\Delta_r A}{\Delta_s B}=0.
\]
\end{lemma}
\begin{proof}
The increments are square integrable, so Cauchy--Schwarz makes their
inner product integrable. By the definition of $\Delta_s B$,
\[
 \begin{aligned}
 \E[\Delta_s B\mid\mathcal A_{s-1}]
 &=\E\!\left[\E[B\mid\mathcal A_s]\mid\mathcal A_{s-1}\right]
   -\E[B\mid\mathcal A_{s-1}]\\
 &=\E[B\mid\mathcal A_{s-1}]-\E[B\mid\mathcal A_{s-1}]=0.
 \end{aligned}
\]
The second equality follows from the \emph{tower property}~\cite{Kallenberg}: averaging
the conditional expectation given $\mathcal A_s$ over the information
not yet available at level $s-1$ gives the conditional expectation
given $\mathcal A_{s-1}$.
Since $r<s$, the earlier increment $\Delta_r A$ is already
known at level $s-1$. Conditioning the inner product at that level gives
\begin{equation}\label{eq:orthincrements}
 \begin{aligned}
 \E\ip{\Delta_r A}{\Delta_s B}
 &=\E\!\left[\E[\ip{\Delta_r A}{\Delta_s B}\mid\mathcal A_{s-1}]\right]\\
 &=\E\ip{\Delta_r A}{\E[\Delta_s B\mid\mathcal A_{s-1}]}=0.
 \end{aligned}
\end{equation}
\end{proof}

\begin{lemma}[Levels at which increments can be nonzero]\label{lem:incrementsupport}
For $0\le d\le N$, the point and gradient satisfy
\[
 \Delta_r x_d=\Delta_r g_d=0\qquad(d<r\le N).
\]
For each $0\le k<N$ and $0\le r\le N$, the noise satisfies
\begin{equation}\label{eq:noisesupport}
 \Delta_r \varepsilon_k=
 \begin{cases}\varepsilon_k,&r=k+1,\\0,&r\ne k+1.\end{cases}
\end{equation}
\end{lemma}
\begin{proof}
The vectors $x_d$ and $g_d$ are $\mathcal A_d$-measurable. For $r>d$,
both $\mathcal A_{r-1}$ and $\mathcal A_r$ contain this information,
so their conditional expectations at both levels equal the vectors
themselves. Subtracting the two conditional expectations gives
$\Delta_r x_d=\Delta_r g_d=0$.

For the noise, conditional mean zero says that $\E_k[\varepsilon_k]=0$.
For $r<k$, the tower property gives
$\E_r[\varepsilon_k]=\E_r[\E_k[\varepsilon_k]]=0$.
The noise is $\mathcal A_{k+1}$-measurable, so
$\E_r[\varepsilon_k]=\varepsilon_k$ for $r\ge k+1$.
Thus $\Delta_0 \varepsilon_k=\E_0[\varepsilon_k]=0$, and taking successive differences
for $r\ge1$ proves \eqref{eq:noisesupport}.
\end{proof}

\paragraph{Column labels and expected Gram matrices.}
At level zero, only point and gradient columns can contribute to $\Delta_0 Z$.
At level $r\ge1$, the only columns that can contribute to $\Delta_r Z$ are those for the
points $x_d$ and gradients $g_d$ with
$d\ge r$, and the
noise $\varepsilon_{r-1}$
from call $r-1$, by Lemma~\ref{lem:incrementsupport}. The ordered lists
of retained column labels are
\begin{equation}\label{eq:retained}
\begin{aligned}
 J_0&=(X_0,\ldots,X_N,G_0,\ldots,G_N),\\
 J_r&=(X_r,\ldots,X_N,G_r,\ldots,G_N,E_{r-1})
       \quad(1\le r\le N).
\end{aligned}
\end{equation}
Every column of $\Delta_rZ$ whose label is outside $J_r$ is zero.
We write $\mathbb S^{J}$ for the space
of real symmetric matrices
whose rows and columns are indexed by $J$.

\begin{definition}[Block representation of a stochastic instance]\label{def:block-representation}
For a stochastic instance (Definition~\ref{def:adapted-data}),
let $Z$ be its instance matrix \eqref{eq:trajectorymatrix}, with
increments defined by \eqref{eq:increments}. Define
\begin{equation}\label{eq:extraction}
 H_r=\E[(\Delta_rZ)^\top\Delta_rZ]
       \in\mathbb S^{J},\qquad f_d=\E f(x_d)
       \quad(0\le r,d\le N).
\end{equation}
The matrix blocks $H_0,\ldots,H_N$ and the expected function values
$f_0,\ldots,f_N$ together form the \emph{block representation}
$z=(H_0,\ldots,H_N,f_0,\ldots,f_N)$ of
the instance.
\end{definition}

We first form the Gram matrix of the random increment columns, then
take its expectation. In particular,
\[
 H_r[a,a']
 =\E\ip{(\Delta_rZ)e_a}{(\Delta_rZ)e_{a'}}\quad(a,a'\in J),
\]
where $e_a$ and $e_{a'}$ select columns of $\Delta_rZ$.
The inner product of the selected columns is random, and its expectation
is the deterministic entry $H_r[a,a']$.
Write $H=(H_0,\ldots,H_N)$ for this family of matrices.
Each matrix is positive semidefinite because, for every $v\in\R^J$,
$v^\top H_rv=\E\norm{\Delta_rZ\,v}^2\ge0$.
The entry formula gives $H_r[a,a']=0$ whenever $a$ or $a'$ lies
outside $J_r$, because the corresponding column of $\Delta_rZ$ is zero.

All these blocks have the common row and column index set $J$, so
they can be added. To collect the contributions from increment levels
$0,\ldots,\ell$, define the cumulative matrices
\begin{equation}\label{eq:cumulative}
 C_\ell=\sum_{r=0}^{\ell}H_r\in\mathbb S^{J},\qquad 0\le\ell\le N.
\end{equation}
\begin{lemma}[Expected Gram matrices of conditional expectations]\label{lem:processblocks}
Let $z$ be the block representation of a stochastic instance
(Definition~\ref{def:block-representation}), and define $C_\ell$ by
\eqref{eq:cumulative}. Then, for $0\le\ell\le N$,
\begin{equation}\label{eq:processblocks}
 C_\ell=\E[(\E_\ell[Z])^\top\E_\ell[Z]],\qquad C_N=\E[Z^\top Z].
\end{equation}
\end{lemma}
\begin{proof}
For $r\ne s$, apply Lemma~\ref{lem:orthincrements} to each pair of
columns of $\Delta_r Z$ and $\Delta_s Z$. Their expected inner products
vanish, so
\begin{equation}\label{eq:crossmatrixzero}
 \E[(\Delta_rZ)^\top\Delta_sZ]=0\qquad(r\ne s).
\end{equation}

By \eqref{eq:increments}, the increment sum telescopes:
$\E_\ell[Z]=\sum_{r=0}^{\ell}\Delta_rZ$.
Expanding the Gram product gives the double sum below.
Equation~\eqref{eq:crossmatrixzero} removes all terms with $r\ne s$
in the third equality:
\[
 \begin{aligned}
 \E[(\E_\ell[Z])^\top\E_\ell[Z]]
 &=\E\!\left[\left(\sum_{r=0}^{\ell}\Delta_rZ\right)^\top
                    \left(\sum_{s=0}^{\ell}\Delta_sZ\right)\right]\\
 &=\sum_{r=0}^{\ell}\sum_{s=0}^{\ell}
           \E[(\Delta_rZ)^\top\Delta_sZ]\\
 &=\sum_{r=0}^{\ell}\E[(\Delta_rZ)^\top\Delta_rZ]
   =\sum_{r=0}^{\ell}H_r=C_\ell.
 \end{aligned}
\]
Finally, every column of $Z$ is $\mathcal A_N$-measurable, so
$\E_N[Z]=Z$. Taking $\ell=N$ yields $C_N=\E[Z^\top Z]$.
\end{proof}

By \eqref{eq:processblocks}, $C_\ell$ is the expected
Gram matrix of $\E_\ell[Z]$. Consequently, for any fixed coefficient
vectors $\alpha,\beta\in\R^J$,
\begin{equation}\label{eq:alpha}
 \E\ip{\E_\ell[Z\alpha]}{\E_\ell[Z\beta]}
      =\alpha^\top C_\ell\beta.
\end{equation}

\subsection{Interpolation in block coordinates}\label{sec:block-interpolation}
\begingroup
We first express the transformed vectors $p(x_d)$ and
$q(x_d)$ as linear combinations of the columns of $Z$.
The coefficient vectors for the transformed data are
\begin{equation}\label{eq:supportcoefficients}
 a_d^q=e_{G_d}-\mu e_{X_d},\qquad a_d^p=e_{X_d}-a_d^q/M.
\end{equation}
By the definition of $Z$ in \eqref{eq:trajectorymatrix}, $Ze_{X_d}=x_d$, $Za_d^q=q(x_d)$, and
$Za_d^p=p(x_d)$.
\par\endgroup

\begingroup
We next express the expectations of the transformed
scalars $\psi(x_d)$ and $\theta(x_d)$ in the same block coordinates.
Recall from
\eqref{eq:supportcoordinates} and \eqref{eq:supportrows} that
\[
 \psi(x_d)=f(x_d)-\frac\mu2\norm{x_d}^2
                       -\frac1{2M}\norm{q(x_d)}^2,
 \qquad
 \theta(x_d)=\ip{p(x_d)}{q(x_d)}-\psi(x_d).
\]
These are random scalars obtained by evaluating $\psi$ and $\theta$
at the point $x_d$. To express their expectations in terms of $f_d$ and $H_0,\ldots,H_N$, use $f_d=\E f(x_d)$ and
$C_N=\E[Z^\top Z]$ from \eqref{eq:extraction} and
\eqref{eq:processblocks}. For any fixed coefficient vectors
$\alpha,\beta\in\R^J$,
\[
 \alpha^\top C_N\beta
 =\E[\alpha^\top Z^\top Z\beta]
 =\E\ip{Z\alpha}{Z\beta}.
\]
In particular,
\begin{equation}\label{eq:expected-gram-entries}
 \begin{aligned}
 e_{X_d}^\top C_N e_{X_d}&=\E\norm{x_d}^2,\\
 (a_d^q)^\top C_Na_d^q&=\E\norm{q(x_d)}^2,\\
 (a_d^p)^\top C_Na_d^q&=\E\ip{p(x_d)}{q(x_d)}.
 \end{aligned}
\end{equation}
Since $C_N=\sum_{r=0}^N H_r$,
the following expressions
are linear in the matrix and scalar variables of the SDP.
\begin{equation}\label{eq:supportvalues}
 \Psi_d=f_d-\frac\mu2e_{X_d}^\top C_N e_{X_d}-\frac1{2M}(a_d^q)^\top C_N a_d^q,
 \qquad \Theta_d=(a_d^p)^\top C_N a_d^q-\Psi_d.
\end{equation}
\begingroup
When $H_r$ and $f_d$ are defined by \eqref{eq:extraction}, substituting the three identities in
\eqref{eq:expected-gram-entries} into \eqref{eq:supportvalues} gives
\begin{equation}\label{eq:expected-transformed-values}
 \Psi_d=\E[\psi(x_d)],\qquad \Theta_d=\E[\theta(x_d)].
\end{equation}
\par\endgroup
For $r>d$, the entries of $e_{X_d},a_d^q,a_d^p$
indexed by $J_r$ are zero, by \eqref{eq:retained} and
\eqref{eq:supportcoefficients}. Thus the blocks
$H_{d+1},\ldots,H_N$ in
$C_N=\sum_{r=0}^N H_r$ contribute zero to the products
defining $\Psi_d$ and $\Theta_d$. We may therefore replace $C_N$
by $C_d$ in these expressions.

\par\endgroup

For ordered iteration indices $d,d'$, let $m=\min(d,d')$. Using the block coordinates above, define
\begin{equation}\label{eq:slackdefinition}
 S_{d,d',\ell}(z)=\Psi_d+\Theta_{d'}-(a_d^p)^\top C_\ell a_{d'}^q
 \quad(0\le\ell\le m).
\end{equation}
When $z$ is the block representation of a stochastic instance,
$S_{d,d',\ell}(z)$ is the expected slack in the conditional interpolation
inequality \eqref{eq:twoaverages} for $x_d$ and $x_{d'}$ at level $\ell$.
Indeed, substituting \eqref{eq:expected-transformed-values} for the two
scalar terms in \eqref{eq:slackdefinition} and \eqref{eq:alpha} for the
matrix product gives
\begin{equation}\label{eq:slack-expectation}
 S_{d,d',\ell}(z)
 =\E[\psi(x_d)]+\E[\theta(x_{d'})]
  -\E\ip{\E_\ell[p(x_d)]}{\E_\ell[q(x_{d'})]}.
\end{equation}
To see the expected slack in \eqref{eq:slack-expectation}, take
expectations in \eqref{eq:twoaverages}. The tower property gives the
first two terms, while the inner product retains both conditional means.
Since \eqref{eq:twoaverages} holds almost surely by
Lemma~\ref{lem:twoaverages}, $S_{d,d',\ell}(z)\ge0$.

\subsection{Prescribed moments and SDP feasibility}\label{sec:coordinates}
We now start with the prescribed moments and expected function values.
The moments determine the matrix blocks $H_0,\ldots,H_N$ uniquely.
If the data arise from a stochastic instance, these blocks and the prescribed
function values must together satisfy the SDP constraints derived below.

\begingroup
\begin{lemma}[Correspondence between prescribed moments and matrix blocks]\label{lem:moment-recovery}
Let $H_0,\ldots,H_N$ be the matrix blocks of a stochastic instance
(Definition~\ref{def:block-representation}). Its moments in
\eqref{eq:prescribed-point-gradient-moments}--\eqref{eq:prescribed-noise-moments}
satisfy
\begin{equation}\label{eq:momentmap}
\begin{aligned}
 m^{xx}_{d,d'\mid\ell}&=\sum_{r=0}^{\ell}H_r[X_d,X_{d'}],&
 m^{xg}_{d,d'\mid\ell}&=\sum_{r=0}^{\ell}H_r[X_d,G_{d'}],&
 m^{gg}_{d,d'\mid\ell}&=\sum_{r=0}^{\ell}H_r[G_d,G_{d'}],\\
 m_k^{\varepsilon\varepsilon}&=H_{k+1}[E_k,E_k],&
 m_{k,d}^{\varepsilon x}&=H_{k+1}[E_k,X_d],&
 m_{k,d}^{\varepsilon g}&=H_{k+1}[E_k,G_d].
\end{aligned}
\end{equation}
Conversely, for prescribed moments as in Definition~\ref{def:prescribed-data},
there is a unique family
$H_r\in\mathbb S^{J}$, $0\le r\le N$, with all rows and columns outside $J_r$ zero, satisfying
\eqref{eq:momentmap}.
\end{lemma}
\begin{proof}
Consider the $xx$ identity in the first row of
\eqref{eq:momentmap}. By \eqref{eq:extraction},
\[
 H_r[X_d,X_{d'}]=\E\ip{\Delta_r x_d}{\Delta_r x_{d'}}.
\]
At level zero, \eqref{eq:increments} gives
$\Delta_0 x_d=\E_0[x_d]$, so $H_0[X_d,X_{d'}]=m^{xx}_{d,d'\mid0}$.
For $1\le r\le\min(d,d')$, expand
the two increments.
To evaluate the first mixed term, condition on the information at level $r-1$.
The factor $\E_{r-1}[x_{d'}]$ is already known at that level, so
\[
\begin{aligned}
 \E\ip{\E_r[x_d]}{\E_{r-1}[x_{d'}]}
 &=\E\ip{\E_{r-1}[\E_r[x_d]]}{\E_{r-1}[x_{d'}]}\\
 &=\E\ip{\E_{r-1}[x_d]}{\E_{r-1}[x_{d'}]}
 =m^{xx}_{d,d'\mid r-1}.
\end{aligned}
\]
The second equality uses the tower property.
Interchanging $d$ and $d'$ gives the same value for the other mixed term. Thus
\[
 H_r[X_d,X_{d'}]
 =m^{xx}_{d,d'\mid r}-2m^{xx}_{d,d'\mid r-1}+m^{xx}_{d,d'\mid r-1}
 =m^{xx}_{d,d'\mid r}-m^{xx}_{d,d'\mid r-1}.
\]
Adding these differences through level $\ell$ to the level-zero entry
gives $m^{xx}_{d,d'\mid\ell}$ by telescoping. The same calculation with
a gradient in the second column or in both columns gives the $xg$ and $gg$ identities.
For the second row, \eqref{eq:noisesupport} gives
$\Delta_{k+1}\varepsilon_k=\varepsilon_k$ and all other noise increments
zero. Orthogonality of distinct increment levels
(Lemma~\ref{lem:orthincrements}) therefore leaves only the entries of
$H_{k+1}$ in each noise moment.

Conversely, start with the prescribed moments.
For each $xx$, $xg$, or $gg$ entry, take its level-zero moment as the entry of $H_0$.
For $1\le r\le\min(d,d')$, take the level-$r$ moment minus the
level-$(r-1)$ moment as the corresponding entry of $H_r$.
These choices satisfy the first row of \eqref{eq:momentmap} by telescoping. For $r\ge1$, the only
noise label in $J_r$ is $E_{r-1}$, so the second row of
\eqref{eq:momentmap}, with $k=r-1$, gives its entire row within $J_r$.
Complete each block by symmetry and set all entries outside
$J_r\times J_r$ to zero. The prescribed $xx$ and $gg$ moments are symmetric,
so these assignments are consistent. Every entry is forced by \eqref{eq:momentmap},
symmetry, or the zero pattern, proving uniqueness.
\end{proof}

\par\endgroup

The following proposition collects the necessary conditions that will
also be used in the finite-tree analysis.

\begin{proposition}[Necessary conditions]\label{prop:general-extraction}
Given a stochastic instance, form its block representation $z$
as in Definition~\ref{def:block-representation}.
With $C_\ell$ defined by \eqref{eq:cumulative} and $S_{d,d',\ell}$ by
\eqref{eq:slackdefinition}, $z$ belongs to the set
\begin{subequations}\label{eq:commonconditions}
\begin{empheq}[left={\K:=\empheqlbrace\,z\,\empheqlvert\;},
               right={\;\empheqrbrace.}]{alignat=2}
 &H_r\succeq0
 &&\quad(0\le r\le N),\label{eq:commonconditions-psd}\\
 &H_r[a,a']=0\quad\text{if }a\notin J_r\text{ or }a'\notin J_r
 &&\quad(0\le r\le N),\label{eq:commonconditions-zeros}\\
 &C_N[E_k,E_k]\le\sigma_k^2+\eta_k^2 C_N[G_k,G_k]
 &&\quad(0\le k<N),\label{eq:commonconditions-noise}\\
 &S_{d,d',\ell}(z)\ge0
 &&\quad(0\le d,d'\le N,\ 0\le\ell\le\min(d,d'))\label{eq:commonconditions-interpolation}
\end{empheq}
\end{subequations}
\end{proposition}
\begin{proof}
By \eqref{eq:extraction}, $H_r$ is the expectation of a Gram matrix,
so it satisfies \eqref{eq:commonconditions-psd}. By Lemma~\ref{lem:incrementsupport},
the columns of $\Delta_r Z$ outside $J_r$ in \eqref{eq:retained} vanish.
Hence the corresponding rows and columns of $H_r$ are zero, as required by
\eqref{eq:commonconditions-zeros}.
To prove the noise bound
\eqref{eq:commonconditions-noise}, take ordinary expectations in
\eqref{eq:noise} and use $C_N=\E[Z^\top Z]$ from \eqref{eq:processblocks}:
\[
 \begin{aligned}
 e_{E_k}^\top C_Ne_{E_k}
 &=\E\norm{\varepsilon_k}^2\\
 &\le\sigma_k^2+\eta_k^2\E\norm{g_k}^2
 =\sigma_k^2+\eta_k^2e_{G_k}^\top C_Ne_{G_k}.
 \end{aligned}
\]

Finally, \eqref{eq:slack-expectation} expresses $S_{d,d',\ell}$ as the
expectation of the slack in \eqref{eq:twoaverages}. Hence
$S_{d,d',\ell}\ge0$ for every admissible $d,d',\ell$, as required by
\eqref{eq:commonconditions-interpolation}.\qedhere

\end{proof}

The two noise assumptions in \eqref{eq:noise}
enter $\K$ in different ways. Taking expectations in the second-moment bound
gives \eqref{eq:commonconditions-noise}. The conditional mean-zero assumption
appears in \eqref{eq:commonconditions-zeros} through the vanishing $E_k$ row
and column of $H_0,\ldots,H_k$. The remaining zeros in
\eqref{eq:commonconditions-zeros} reflect when each noise, point, or gradient
becomes known.

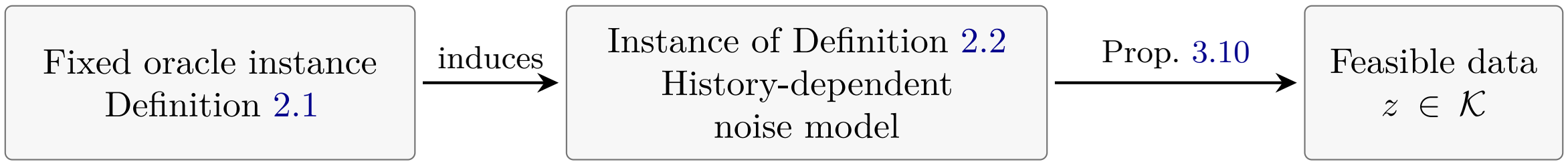
\begin{figure}[!ht]
\centering
\begin{tikzpicture}
\node[interpolation box, text width=3.7cm] (fixed) at (2.1,-1.0)
  {Fixed oracle instance\\Definition~\ref{def:oracle-realization}};
\node[interpolation box, text width=4.4cm] (general) at (8,-1.0)
  {Instance of Definition~\ref{def:adapted-data}\\History-dependent noise model};
\node[interpolation box, text width=2.2cm] (feasible) at (14.2,-1.0)
  {Feasible data\\$z\in\K$};
\draw[interpolation arrow] (fixed) -- node[above,font=\footnotesize] {induces} (general);
\draw[interpolation arrow] (general) -- node[above,font=\footnotesize] {Prop.~\ref{prop:general-extraction}} (feasible);
\end{tikzpicture}
\caption{Every fixed-oracle instance induces an instance of the history-dependent
noise model, whose block representation belongs to $\K$ by
Proposition~\ref{prop:general-extraction}.}
\label{fig:interpolation-necessity}
\end{figure}

\paragraph{Size of the general formulation.}
Write $H_r[J_r,J_r]$ for the principal submatrix
indexed by $J_r$. By
\eqref{eq:commonconditions-zeros}, every entry of $H_r$ outside this submatrix is zero, so
\[
 H_r\succeq0
 \quad\Longleftrightarrow\quad H_r[J_r,J_r]\succeq0.
\]
Thus each positive semidefinite constraint in \eqref{eq:commonconditions-psd}
can be represented by a block of order $|J_r|$. These orders are
$2N+2$ for $r=0$ and $2(N-r+1)+1$ for $1\le r\le N$, giving
$2N+2,2N+1,2N-1,\ldots,3$.
There are $N+1$ blocks, each of order at most $2N+2$,
so together they contain $O(N^3)$ free matrix entries.
There are also $N+1$ coordinates $f_0,\ldots,f_N$ for expected function values,
$\sum_{j=1}^{N+1}j^2$ listed interpolation inequalities indexed by
$(d,d',\ell)$, and $N$ noise bounds. After eliminating the fixed zero entries, \eqref{eq:commonconditions}
uses $O(N^3)$ scalar variables and scalar inequalities.

\section{Exact interpolation on finite uniform trees}\label{sec:reduction}\label{sec:fulltree}
Section~\ref{sec:general} gave necessary conditions for fixed-oracle interpolation.
To prove in Section~\ref{sec:comparison} that these conditions suffice for
approximate realizability, we first answer an exact interpolation question
on a finite tree. Suppose the initial point is fixed and each call has
$b\ge2$ equally likely outcomes after every history. Which feasible
solutions of the interpolation SDP \eqref{eq:commonconditions} can be realized exactly on such a tree?

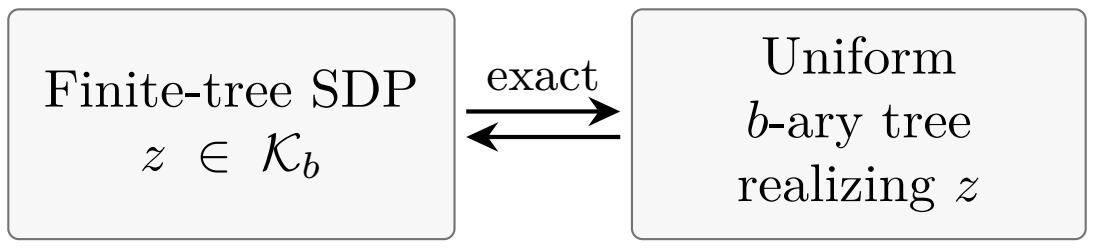
\begin{figure}[H]
\centering
\begin{tikzpicture}
\node[interpolation box, text width=2.6cm] (finite) at (5.65,-3.22)
  {Finite-tree SDP\\$z\in\K_b$};
\node[interpolation box, text width=2.65cm] (tree) at (9.8,-3.22)
  {Uniform $b$-ary tree\\realizing $z$};
\draw[interpolation arrow] ([yshift=2.4pt]finite.east) -- node[above,font=\footnotesize]
  {exact} ([yshift=2.4pt]tree.west);
\draw[interpolation arrow] ([yshift=-2.4pt]tree.west) -- ([yshift=-2.4pt]finite.east);
\end{tikzpicture}
\caption{Exact correspondence for fixed branching factor $b$.
Sections~\ref{sec:treeinstances}--\ref{sec:reducedprogram} establish necessity
by showing that the block representation of every uniform $b$-ary tree belongs
to $\K_b$ (Proposition~\ref{prop:extraction}). Section~\ref{sec:realization}
proves sufficiency by constructing, for each $z\in\K_b$, a uniform $b$-ary tree
realizing $z$ (Theorem~\ref{thm:finite}).}
\label{fig:finite-tree-correspondence}
\end{figure}

We first show that uniform branching gives an interpolation inequality
relating consecutive levels of the tree. We then prove that every list of blocks and function values satisfying this inequality and
the conditions of Proposition~\ref{prop:general-extraction} can be realized
exactly by a uniform $b$-ary tree (Theorem~\ref{thm:finite}). The
matrix sizes and the number of scalar inequalities are independent of $b$.
In Figure~\ref{fig:finite-tree-correspondence}, $\K_b$ denotes the feasible set
of the finite-tree SDP derived below.

\subsection{Uniform-tree instances}\label{sec:treeinstances}\label{sec:finite-history}
A run on the tree starts at the root with the fixed initial point.
At each call, the current node specifies the query point, and the outcome
selects one of its $b$ children. The selected child records the noise for
that call and the next point.

We write $u=(u_1,\ldots,u_d)$ for the node reached after outcomes
$u_1,\ldots,u_d\in\{1,\ldots,b\}$ and $|u|=d$ for its depth.
The root $\rho$ corresponds to the empty sequence. Let $\mathcal V$ be
the node set and $\mathcal V_d$ the set of nodes at depth $d$. The ancestor of $u$ at depth $r$ is represented by
\[
 u|r=(u_1,\ldots,u_r),\qquad 0\le r\le d.
\]
In particular, $u|0=\rho$ and $u|d=u$.
For a parent $w$ and $i=1,\ldots,b$, write $wi$ for the child reached
from $w$ when outcome $i$ occurs. The vector $\varepsilon_{wi}$ is the noise
at the call made at $w$ for that outcome.
The \emph{common-prefix length} of two nodes is the depth
of the deepest node shared by their root-to-node paths. If one node is
an ancestor of the other, this is the depth of the ancestor.

\begin{definition}[Uniform-tree instance]\label{def:tree-realization}
Fix an integer $b\ge2$. A \emph{uniform-tree instance} on the uniform $b$-ary tree of depth $N$
consists of a positive integer $n$, one function $f\in\F_{\mu,L}$
on $\R^n$, a fixed point $x_u\in\R^n$ at every node $u$, and a fixed
incoming noise vector $\varepsilon_u\in\R^n$ at every nonroot node $u$.
Set $g_u=\nabla f(x_u)$ and $f_u=f(x_u)$. At every parent $w$
of depth $k<N$, the noises satisfy
\begin{equation}\label{eq:tree-noise}
 \frac1b\sum_{i=1}^b\varepsilon_{wi}=0,\qquad
 \frac1b\sum_{i=1}^b\norm{\varepsilon_{wi}}^2
       \le\sigma_k^2+\eta_k^2\norm{g_w}^2.
\end{equation}
Sampling starts at the root and selects each child with probability
$1/b$ conditional on reaching its parent. At depth $k$, the available
information consists of the first $k$ selected outcome indices, and
conditional expectations are taken given this information. The initial
seed is constant.
\end{definition}

Conditional on reaching a parent $w$, each of its $b$ children is equally likely.
The two averages in \eqref{eq:tree-noise} therefore give the conditional mean
and conditional second moment of the noise at $w$ in \eqref{eq:noise}. Hence a
uniform-tree instance defines an instance of the history-dependent noise model
(Definition~\ref{def:adapted-data}).
In the fixed oracle model (Definition~\ref{def:oracle-realization}), two parents with the same query
$x$ at call $k$ both receive $G(x,\xi_k)$. The fresh sample $\xi_k$
has law $\mathsf P_k$ independently of the history, so the oracle gives
the same noise law at both parents. A tree that assigns them different
noise laws therefore cannot be realized by one oracle at those query points.

\paragraph{Node indices and iteration indices.}
For a fixed node $u$, $g_u$ is a deterministic vector attached to that
node. By contrast, $g_d$ is the random gradient at iteration $d$: its
value is the gradient attached to whichever depth-$d$ node the sampled
path visits. The same distinction applies to the query points $x_u$
and $x_d$.

\subsection{Conditional expectations on a uniform tree}\label{sec:tree-averages}
We now connect the fixed node data of Section~\ref{sec:treeinstances}
to the random instance matrix $Z$ in \eqref{eq:trajectorymatrix}.
Sampling a path selects the point, gradient, and noise encountered at
each iteration. On a uniform tree, conditional expectations become
ordinary averages over descendants, so the block representation in
Definition~\ref{def:block-representation} can be computed by finite sums.

\paragraph{The random vectors along a sampled path.}
Choose a leaf
$U=(I_1,\ldots,I_N)$ uniformly from $\mathcal V_N$:
each of the $b^N$ leaves has probability $b^{-N}$. Equivalently, start at
the root and choose each successive child uniformly among its $b$
children. Here $I_r$ is the outcome index selected at step $r$. The leaf
specifies the unique path from the root to that leaf. Let $U_d=U|d$ be the node on this path
at depth $d$, so $U_0=\rho$ and $U_N=U$. Define the vectors encountered
along the selected path by
\[
 x_d:=x_{U_d},\qquad g_d:=g_{U_d}\quad(0\le d\le N),\qquad
 \varepsilon_k:=\varepsilon_{U_{k+1}}\quad(0\le k<N).
\]
If the sampled path reaches node $u$ at depth $d$, then
$x_d=x_u$ and $g_d=g_u$.
At the root, every run therefore starts with $x_0=x_\rho$ and $g_0=g_\rho$.
The noise at call $k$ is determined when the path moves from the parent $U_k$
to the selected child $U_{k+1}$, which is why $\varepsilon_k=\varepsilon_{U_{k+1}}$.
The vectors $x_d$, $g_d$, and $\varepsilon_k$ occupy columns $X_d$, $G_d$,
and $E_k$, respectively, of the instance matrix $Z$ in
\eqref{eq:trajectorymatrix}.

\paragraph{Conditional expectations as descendant averages.}
The node $U_r$ records the first $r$ outcomes, so $\mathcal A_r=\sigma(U_r)$.
For a node $w$ at depth $r$ and $r\le d\le N$, let $\mathcal D_d(w)$ be
the set of depth-$d$ nodes whose path from the root passes through $w$.
Given $U_r=w$, each of the $b^{d-r}$ nodes in $\mathcal D_d(w)$ is equally
likely, since each of the next $d-r$ child choices is uniform. Thus the
conditional mean of the gradient at depth $d$ is
\[
 \E[g_d\mid U_r=w]
 =\frac1{b^{d-r}}\sum_{v\in\mathcal D_d(w)}g_v.
\]

More generally, let $A_v$ be the value of a scalar, vector, or matrix
at leaf $v$, and set $A=A_U$. All $b^N$ leaves are equally likely, and
given $U_r=w$, the $b^{N-r}$ leaves below $w$ are equally likely. Hence
\begin{equation}\label{eq:tree-descendant-averages}
 \E A=\frac1{b^N}\sum_{v\in\mathcal V_N}A_v,\qquad
 \E[A\mid U_r=w]
 =\frac1{b^{N-r}}\sum_{v\in\mathcal D_N(w)}A_v.
\end{equation}

\subsection{The branching inequality on a uniform tree}\label{sec:sdp}\label{sec:branching-count}
Fix a uniform $b$-ary tree instance with block representation $z$, and fix
two depths $d,d'$. Write $m=\min(d,d')$ and
$S_\ell=S_{d,d',\ell}(z)$ for $0\le\ell\le m$. Section~\ref{sec:general} gives $S_\ell\ge0$.
Uniform branching gives the stronger condition $S_\ell\ge b^{-1}S_{\ell+1}$ for $\ell<m$.
The main idea is to interpret $S_\ell$ as the average interpolation gap over
all ordered node pairs whose paths share the first $\ell$ edges. For $\ell<m$,
exactly a fraction $1/b$ of these pairs also share the next edge. Their
average gap is $S_{\ell+1}$, and every remaining pair has a nonnegative gap.

At a node $u$, let $p_u,q_u,\psi_u,\theta_u$ be the transformed data
from \eqref{eq:supportcoordinates}. By Definition~\ref{def:tree-realization},
the same function $f\in\F_{\mu,L}$ gives $f_u=f(x_u)$ and $g_u=\nabla f(x_u)$
at every node $u$. Applying \eqref{eq:supportrows} to the data at nodes $u$
and $v$ therefore gives $\mathcal G_{uv}=\psi_u+\theta_v-\ip{p_u}{q_v}\ge0$
for every ordered pair $(u,v)$.

\begin{lemma}[Average gap over pairs with a common prefix]\label{lem:pair-average}
For $0\le\ell\le\min(d,d')$, let $\Lambda_\ell$ be the set of ordered pairs $(u,v)$ at depths $d,d'$
whose paths share at least the first $\ell$ edges. There are
$|\Lambda_\ell|=b^{d+d'-\ell}$ such pairs, and their average interpolation gap is
\begin{equation}\label{eq:expectedgapidentity}
 S_\ell
 =\frac{1}{|\Lambda_\ell|}\sum_{(u,v)\in \Lambda_\ell}\mathcal G_{uv}.
\end{equation}
\end{lemma}
\begin{proof}
Fix a node $w$ at depth $\ell$. Let $D(w)$ and $D'(w)$ be its sets of
descendants at depths $d$ and $d'$, respectively, including $w$ itself
when the corresponding depth is $\ell$. Averaging the gaps over
$D(w)\times D'(w)$ gives
\begin{equation}\label{eq:fixed-node-average}
\begin{aligned}
 \frac{1}{|D(w)|\,|D'(w)|}\sum_{u\in D(w)}\sum_{v\in D'(w)}\mathcal G_{uv}
  &=\frac{1}{|D(w)|}\sum_{u\in D(w)}\psi_u
    +\frac{1}{|D'(w)|}\sum_{v\in D'(w)}\theta_v\\
  &\quad-\left\langle
      \frac{1}{|D(w)|}\sum_{u\in D(w)}p_u,\,
      \frac{1}{|D'(w)|}\sum_{v\in D'(w)}q_v\right\rangle .
\end{aligned}
\end{equation}
Indeed, each $\psi_u$ occurs $|D'(w)|$ times and each $\theta_v$ occurs
$|D(w)|$ times. Expanding the inner product of the two averages gives
each pairing $\ip{p_u}{q_v}$ exactly once with weight $1/(|D(w)|\,|D'(w)|)$.

Let $U_r$ denote the node visited at depth $r$ on a uniformly sampled
path. Given $U_\ell=w$, every node of $D(w)$ is equally likely at depth $d$,
and every node of $D'(w)$ is equally likely at depth $d'$. Thus the four
averages on the right of \eqref{eq:fixed-node-average}
are
\[
\begin{aligned}
 \frac1{|D(w)|}\sum_{u\in D(w)}\psi_u
   &=\E[\psi(x_d)\mid U_\ell=w],&
 \frac1{|D'(w)|}\sum_{v\in D'(w)}\theta_v
   &=\E[\theta(x_{d'})\mid U_\ell=w],\\
 \frac1{|D(w)|}\sum_{u\in D(w)}p_u
   &=\E[p(x_d)\mid U_\ell=w],&
 \frac1{|D'(w)|}\sum_{v\in D'(w)}q_v
   &=\E[q(x_{d'})\mid U_\ell=w].
\end{aligned}
\]

Now sum \eqref{eq:fixed-node-average} over the $b^\ell$ nodes $w$ at depth $\ell$
and divide by $b^\ell$. On the left, each $w$ contributes the average gap over
$D(w)\times D'(w)$.
These groups partition $\Lambda_\ell$ because each pair has exactly one common ancestor at depth $\ell$.
Each group contains $b^{d-\ell}b^{d'-\ell}$
ordered pairs, so $|\Lambda_\ell|=b^\ell\,b^{d-\ell}b^{d'-\ell}=b^{d+d'-\ell}$.
Since every group contains the same number of pairs, this average
gives every pair in $\Lambda_\ell$ the same weight.

By the conditional-mean identities above, the first two terms on the right of
\eqref{eq:fixed-node-average} are
$\E[\psi(x_d)\mid U_\ell=w]$ and $\E[\theta(x_{d'})\mid U_\ell=w]$.
Averaging over $w$ therefore gives
$\E[\psi(x_d)]$ and
$\E[\theta(x_{d'})]$, respectively, by the law of total expectation.
For the third term, averaging over $w$ gives the expectation of the inner product of the two conditional means.
Thus averaging \eqref{eq:fixed-node-average} gives
\[
 \frac{1}{|\Lambda_\ell|}\sum_{(u,v)\in\Lambda_\ell}\mathcal G_{uv}=
 \E[\psi(x_d)]+\E[\theta(x_{d'})]
 -\E\ip{\E_\ell[p(x_d)]}{\E_\ell[q(x_{d'})]}=S_\ell,
\]
where the last equality is \eqref{eq:slack-expectation}.
\end{proof}

\begin{corollary}[Branching inequality on a uniform tree]\label{cor:tree-branching}
Fix a uniform $b$-ary tree instance with block representation $z$ and depths
$d,d'$. Let $m=\min(d,d')$ and $S_\ell=S_{d,d',\ell}(z)$ for $0\le\ell\le m$.
Then $S_m\ge0$, and for every $0\le\ell<m$,
\begin{equation}\label{eq:collision}
 S_\ell\ge\frac1b S_{\ell+1}.
\end{equation}
\end{corollary}
\begin{proof}
For $\ell<m$, the pairs that also share the next edge form
$\Lambda_{\ell+1}\subseteq \Lambda_\ell$. By Lemma~\ref{lem:pair-average},
$|\Lambda_{\ell+1}|=|\Lambda_\ell|/b$. Subtracting the sums given by \eqref{eq:expectedgapidentity} for these two sets
leaves exactly the gaps of pairs whose paths separate at the next edge. Thus
\[
 |\Lambda_\ell|S_\ell-|\Lambda_{\ell+1}|S_{\ell+1}
 =\sum_{(u,v)\in \Lambda_\ell\setminus \Lambda_{\ell+1}}\mathcal G_{uv}\ge0 .
\]
Dividing by $|\Lambda_\ell|$ gives \eqref{eq:collision}.
When $\ell=m$, at least one path has ended. Equation~\eqref{eq:expectedgapidentity}
expresses $S_m$ as the average of the nonnegative interpolation gaps over
$\Lambda_m$, so $S_m\ge0$.
\end{proof}

\subsection{\texorpdfstring{The finite-tree SDP}{The finite-tree SDP}}\label{sec:reducedprogram}
\begingroup
We combine the necessary conditions \eqref{eq:commonconditions}
with the branching inequality \eqref{eq:collision}.
The correspondence between blocks with the prescribed zeros and the prescribed scalar moments is the invertible
map \eqref{eq:momentmap}, whose inverse is given in
Lemma~\ref{lem:moment-recovery}.
We now seek conditions under which a list
\[
 \begin{gathered}
 z=(H_0,\ldots,H_N,f_0,\ldots,f_N),\\
 H_r\in\mathbb S^{J},\qquad f_d\in\mathbb R
 \quad(0\le r,d\le N),
 \end{gathered}
\]
is the block representation (Definition~\ref{def:block-representation}) of a uniform $b$-ary tree instance.
For this list, define $C_\ell$ by \eqref{eq:cumulative}, $\Psi_d,\Theta_d$ by
\eqref{eq:supportvalues}, and $S_{d,d',\ell}$ by \eqref{eq:slackdefinition}.
Using the same variables as in \eqref{eq:commonconditions}, we define the
feasible set of the finite-tree SDP by
\par\endgroup
\begin{subequations}\label{eq:reducedsdp}
\begin{empheq}[left={\K_b:=\empheqlbrace\,z\,\empheqlvert\;},
               right={\;\empheqrbrace.}]{alignat=2}
 &H_r\succeq0
 &&\quad(0\le r\le N),\label{eq:reducedsdp-psd}\\
 &H_r[a,a']=0\quad\text{if }a\notin J_r\text{ or }a'\notin J_r
 &&\quad(0\le r\le N),\label{eq:reducedsdp-zeros}\\
 &C_N[E_k,E_k]\le\sigma_k^2+\eta_k^2 C_N[G_k,G_k]
 &&\quad(0\le k<N),\label{eq:reducedsdp-noise}\\
 &S_{d,d',m}(z)\ge0
 &&\quad(0\le d,d'\le N,\ m=\min(d,d')),\label{eq:reducedsdp-terminal}\\
 &S_{d,d',\ell}(z)\ge b^{-1}S_{d,d',\ell+1}(z)
 &&\quad(0\le d,d'\le N,\ 0\le\ell<m)\label{eq:reducedsdp-branching}
\end{empheq}
\end{subequations}

For each ordered depth pair $d,d'$, start with \eqref{eq:reducedsdp-terminal}
at $\ell=m$ and apply \eqref{eq:reducedsdp-branching} backward to obtain $S_{d,d',\ell}(z)\ge0$ at every earlier level.
Thus the $m$ branching inequalities replace the $m$ earlier nonnegativity
inequalities in \eqref{eq:commonconditions}. The variables, positive
semidefinite block orders, and number of listed constraints are the same as
in \eqref{eq:commonconditions}, and $b$ enters only through the coefficients
in \eqref{eq:reducedsdp-branching}.
A direct PEP formulation on the $T=\sum_{d=0}^N b^d$ nodes would use one
Gram matrix for the $T$ points, $T$ gradients, and $T-1$ incoming noise
vectors. Its order $3T-1$ grows exponentially in $N$ for fixed $b\ge2$.

\begin{proposition}[Necessary conditions for uniform trees]\label{prop:extraction}
Given a uniform-tree instance (Definition~\ref{def:tree-realization}),
let $z$ be its block representation (Definition~\ref{def:block-representation}).
Then $z\in\K_b$.
\end{proposition}
\begin{proof}
A uniform-tree instance satisfies Definition~\ref{def:adapted-data}, so
Proposition~\ref{prop:general-extraction} gives
\eqref{eq:reducedsdp-psd}--\eqref{eq:reducedsdp-noise}.
Corollary~\ref{cor:tree-branching} gives \eqref{eq:reducedsdp-terminal} and \eqref{eq:reducedsdp-branching}.
\end{proof}

We next compare the sets $\K_b$ for different branching factors.
{Setting $b^{-1}=0$ in \eqref{eq:reducedsdp-branching} gives
$S_{d,d',\ell}(z)\ge0$ for $\ell<m$. Condition~\eqref{eq:reducedsdp-terminal}
gives the same inequality at $\ell=m$. We therefore recover exactly the
conditions \eqref{eq:commonconditions} defining $\K$.}

\begin{corollary}[Nested interpolation conditions]\label{cor:nesting}
For integers $2\le b\le c$,
\begin{equation}\label{eq:nesting}
 \K_b\subseteq\K_c\subseteq\K.
\end{equation}
\end{corollary}
\begin{proof}
For each ordered depth pair, backward induction from $S_m\ge0$ and
$S_\ell\ge S_{\ell+1}/b$ gives $S_\ell\ge0$ for every $\ell$.
Since $c\ge b$, the same inequalities imply
$S_\ell\ge S_{\ell+1}/b\ge S_{\ell+1}/c$. All other conditions are
unchanged.
\end{proof}

\subsection{\texorpdfstring{Sufficiency: constructing a tree from a feasible SDP solution}{Sufficiency: constructing a tree from a feasible SDP solution}}\label{sec:realization}
Proposition~\ref{prop:extraction} shows that every uniform $b$-ary tree instance
has a block representation in $\K_b$. We now prove the reverse direction in
Figure~\ref{fig:finite-tree-correspondence} by constructing, for each $z\in\K_b$,
a tree whose block representation is exactly $z$.

We assign a point, a gradient, and a function value to every node of the tree.
Each child also carries the noise vector for the oracle outcome that leads from its parent to that child. At each parent, we verify that the child
noises satisfy the mean-zero and second-moment conditions. For the triples
$(x_u,g_u,f_u)$, we verify the interpolation inequality for every ordered
pair of nodes. Theorem~\ref{thm:finite-interpolation} then gives one function
$f\in\F_{\mu,L}$ with $f(x_u)=f_u$ and $\nabla f(x_u)=g_u$ at every node.
Finally, we sample a path uniformly and verify that the block representation
of the resulting instance equals the prescribed $z$.

\subsubsection{Constructing a matrix at each node}\label{sec:node-matrices}
We assign to
each node $u$ a matrix $\mathcal R_u$, called its \emph{node matrix}.
We first construct the root matrix. For each depth $r=1,\ldots,N$, we construct
each child's matrix from its parent's matrix at depth $r-1$. Each node matrix
has $n$ rows and $|J|$ columns indexed by $J$.
In every node matrix, we partition the rows into the same labeled blocks.
The partition consists of an initial block labeled $\mathrm{init}$ and one block labeled $w$
for each parent node $w$ in the tree.
The table in Example~\ref{ex:tree-reconstruction} shows this row partition for a binary tree of depth two. To form the node matrix
$\mathcal R_{wi}$ at child $wi$, we copy the node matrix $\mathcal R_w$
at its parent $w$ and fill block $w$ in the copy.

At the root $\rho$, the $\mathrm{init}$ block contains $\sqrt{H_0}$,
the unique positive semidefinite square root of $H_0$, and all other
blocks are zero. Thus $\mathcal R_\rho^\top\mathcal R_\rho=H_0$.
For a parent $w$ at depth $r-1$, the following lemma gives the $b$
matrices to place in block $w$, one for each child.

\begin{lemma}[Increments at one parent]\label{lem:sibling-increments}
Let $b\ge2$ be an integer and let $H\in\mathbb S^J$ be positive semidefinite.
There exist real matrices $F_1,\ldots,F_b$ of the same size, with columns
indexed by $J$, such that
\begin{equation}\label{eq:sibling-increments}
 \sum_{i=1}^b F_i=0,\qquad
 F_i^\top F_j=
 \begin{cases}
 H,&i=j,\\
 -H/(b-1),&i\ne j.
 \end{cases}
\end{equation}
\end{lemma}
\begin{proof}
Form the symmetric block matrix $Q$ of order $b|J|$, with diagonal blocks
$H$ and off-diagonal blocks $-H/(b-1)$. With this choice, the blocks in
each row of $Q$ sum to zero. For
$a=(a_1,\ldots,a_b)$ with $a_i\in\R^J$, its quadratic form is
\[
 a^\top Q a=\frac{1}{b-1}\sum_{i<j}(a_i-a_j)^\top H(a_i-a_j)\ge0.
\]
This inequality holds for every $a$, so $Q$ is positive semidefinite.
We can therefore factor it as $Q=F^\top F$.
Partition $F=[F_1\ \cdots\ F_b]$ into $b$ groups of $|J|$ columns,
one per child. By construction, $F_i^\top F_j=Q_{ij}$, which gives the
prescribed diagonal and off-diagonal products in \eqref{eq:sibling-increments}.
It remains to show that $\sum_i F_i=0$. Set $S=\sum_jF_j$.
For each $i$, the $i$th block row of $Q$ gives
\[
 F_i^\top S=\sum_jQ_{ij}=H+(b-1)\left(-\frac{H}{b-1}\right)=0.
\]
Summing over $i$ gives $S^\top S=0$, hence $S=0$.
\end{proof}

For each depth $r=1,\ldots,N$, choose $F_1,\ldots,F_b$ from
Lemma~\ref{lem:sibling-increments} with $H=H_r$. For each parent $w$ at
depth $r-1$, block $w$ has as many rows as $F_1$. Define the \emph{increment}
$D_{wi}$ from parent $w$ to child $wi$ as the $n\times |J|$ matrix with $F_i$ in row block $w$ and zeros
in every other block. The node matrix at $wi$ is then
\begin{equation}\label{eq:treeconstruction}
 \mathcal R_{wi}=\mathcal R_w+D_{wi}.
\end{equation}
Since $\sum_i F_i=0$ by \eqref{eq:sibling-increments} and all $b$ factors are placed in row block $w$,
the increments satisfy $\sum_iD_{wi}=0$. Thus averaging
\eqref{eq:treeconstruction} over the children gives the parent matrix,
\begin{equation}\label{eq:reconstruction-child-average}
 \frac1b\sum_{i=1}^b\mathcal R_{wi}=\mathcal R_w.
\end{equation}
The same placement preserves the products $D_{wi}^\top D_{wj}=F_i^\top F_j$.
Increments at distinct parents occupy disjoint rows, so
$D_{wi}^\top D_{vj}=0$ for $w\ne v$.

\begin{example}[Two steps on a binary tree]\label{ex:tree-reconstruction}
Take $b=2$ and $N=2$. The four row blocks are labeled $\mathrm{init}$,
$\rho$, $(1)$, and $(2)$. For each parent at depth $r-1$, use $\sqrt{H_r}$ in its row
block for the first child and $-\sqrt{H_r}$ for the second. These
factors sum to zero and each has Gram matrix $H_r$.
Each column of the table gives one of the seven node matrices, partitioned
into its four row blocks.
\[
\begin{array}{c|ccccccc}
 \text{row block} & \mathcal R_\rho & \mathcal R_{(1)} & \mathcal R_{(2)}
 & \mathcal R_{(1,1)} & \mathcal R_{(1,2)} & \mathcal R_{(2,1)} & \mathcal R_{(2,2)}\\
 \hline
 \mathrm{init} & \sqrt{H_0} & \sqrt{H_0} & \sqrt{H_0}
 & \sqrt{H_0} & \sqrt{H_0} & \sqrt{H_0} & \sqrt{H_0}\\
 \rho & 0 & \sqrt{H_1} & -\sqrt{H_1}
 & \sqrt{H_1} & \sqrt{H_1} & -\sqrt{H_1} & -\sqrt{H_1}\\
 (1) & 0 & 0 & 0 & \sqrt{H_2} & -\sqrt{H_2} & 0 & 0\\
 (2) & 0 & 0 & 0 & 0 & 0 & \sqrt{H_2} & -\sqrt{H_2}
\end{array}
\]
For example, $\mathcal R_{(1,2)}$ copies $\mathcal R_{(1)}$ and fills
block $(1)$ with $-\sqrt{H_2}$.
\end{example}

\paragraph{Inner products between columns of two node matrices.}
Take two nodes $u,v$ of depths $d,d'$, with common-prefix length $\ell$,
and put $m=\min(d,d')$. By \eqref{eq:treeconstruction},
each node matrix is the root matrix plus the increments along its path.
In $\mathcal R_u^\top\mathcal R_v$, the root contributes $H_0$.
At each depth $r=1,\ldots,\ell$, both paths take the same edge, say from $w$ to $wi$.
Its increment contributes $D_{wi}^\top D_{wi}=F_i^\top F_i=H_r$ by the $i=j$ case of \eqref{eq:sibling-increments}.
The root and the shared edges therefore contribute $H_0+\cdots+H_\ell=C_\ell$.
If $\ell<m$, the next two increments come from distinct children of
the same parent and contribute $-H_{\ell+1}/(b-1)$ by the $i\ne j$ case of
\eqref{eq:sibling-increments}. Every remaining cross term is zero because its factors occupy different
row blocks. If $\ell=m$, one path ends at the last shared node and only
the shared contributions remain. Thus
\begin{equation}\label{eq:framekernel}
 \mathcal R_u^\top\mathcal R_v=
 \begin{cases}
 C_\ell-\dfrac{H_{\ell+1}}{b-1},&\ell<m,\\[4pt]
 C_m,&\ell=m.
 \end{cases}
\end{equation}
For any $\alpha,\beta\in\R^J$,
multiplying \eqref{eq:framekernel} on the left by $\alpha^\top$ and on
the right by $\beta$ gives the inner product
$\ip{\mathcal R_u\alpha}{\mathcal R_v\beta}$. In particular, taking
$v=u$ in \eqref{eq:framekernel} gives $\mathcal R_u^\top\mathcal R_u=C_d$
at every node $u$ of depth $d$.

\subsubsection{\texorpdfstring{Realizing $z$ on the uniform tree}{Realizing z on the uniform tree}}
We use the node matrices $\mathcal R_u$ to construct
the data on the tree. At each node $u$, we select columns of $\mathcal R_u$
for the point $x_u$ and gradient $g_u$ and, if $u$ is a nonroot node, for its
incoming noise. We assign the prescribed function value at each depth.
We verify the noise conditions and find one function that interpolates
the node data. This gives a uniform-tree instance as in Definition~\ref{def:tree-realization}.
We then prove that its block representation equals the prescribed $z$.

\begin{definition}[Tree reconstruction]\label{def:simplex-reconstruction}
Fix an integer $b\ge2$ and a list $z\in\K_b$. Form the node matrices $\mathcal R_u$ by the
recursion in Section~\ref{sec:node-matrices}. The \emph{tree reconstruction of $z$}
consists of the following node data.
At each node $u$ of depth $d$, assign the point $x_u$, gradient $g_u$,
and function value $f_u$ by
\begin{subequations}
\begin{equation}\label{eq:nodevectors}
 x_u=\mathcal R_u e_{X_d},\qquad
 g_u=\mathcal R_u e_{G_d},\qquad f_u=f_d.
\end{equation}
For $u\ne\rho$, define its incoming noise by
\begin{equation}\label{eq:node-incoming-noise}
 \varepsilon_u=\mathcal R_u e_{E_{d-1}}.\qedhere
\end{equation}
\end{subequations}
\end{definition}

To check the noise and interpolation conditions in the proof of
Theorem~\ref{thm:finite}, we first express inner products at a node in terms
of the SDP matrices.
The transformed vectors are
$p_u=\mathcal R_u a_d^p$, $q_u=\mathcal R_u a_d^q$.
For any coefficient vectors $\alpha,\beta\in\R^J$, the identity
$\mathcal R_u^\top\mathcal R_u=C_d$ from \eqref{eq:framekernel} gives
\[
 \ip{\mathcal R_u\alpha}{\mathcal R_u\beta}
 =\alpha^\top\mathcal R_u^\top\mathcal R_u\beta
 =\alpha^\top C_d\beta.
\]
In particular,
\[
 \norm{x_u}^2=e_{X_d}^\top C_d e_{X_d},\qquad
 \ip{p_u}{q_u}=(a_d^p)^\top C_da_d^q.
\]
The same identity applies to every pair among $x_u,g_u,p_u,q_u$.
For $r>d$, the coefficient vectors $e_{X_d},e_{G_d},a_d^p,a_d^q$
vanish on $J_r$, and $H_r$ has zero columns outside $J_r$ by
\eqref{eq:commonconditions-zeros}. Thus multiplying any of these four
vectors by $H_r$ gives zero.
These inner products can therefore be computed with $C_N$ instead of $C_d$.
For example,
\begin{equation}\label{eq:node-gradient-norm}
 \norm{g_u}^2
 =e_{G_d}^\top C_de_{G_d}
 =e_{G_d}^\top C_Ne_{G_d},
\end{equation}
because $C_N-C_d=\sum_{r=d+1}^N H_r$ and $H_re_{G_d}=0$
for every $r>d$.

The next lemma shows that the node matrices at $u$ and at any
descendant of $u$ agree in the columns for the points, gradients, and
noises along the path to $u$.
Thus each leaf matrix collects the vectors along one complete
root-to-leaf path, with shared histories agreeing across leaves.

\begin{lemma}[Consistency along tree paths]\label{lem:path-consistency}
Let $u$ be a node of depth $d$. The node matrix $\mathcal R_u$
satisfies
\[
 \begin{aligned}
 \mathcal R_u e_{X_j}&=x_{u|j},\qquad
 \mathcal R_u e_{G_j}=g_{u|j} &&(0\le j\le d),\\
 \mathcal R_u e_{E_j}&=\varepsilon_{u|j+1} &&(0\le j<d).
 \end{aligned}
\]
\end{lemma}
\begin{proof}
For a child $wi$ at depth $r$, the recursion \eqref{eq:treeconstruction}
adds $D_{wi}e_a$ to column $a$ of the parent matrix $\mathcal R_w$.
By \eqref{eq:sibling-increments}, $\norm{D_{wi}e_a}^2=H_r[a,a]$, which
is zero for $a\notin J_r$ by \eqref{eq:reducedsdp-zeros}. Thus a column
keeps its value all the way from an ancestor to $u$ if its label lies
outside $J_r$ at every subsequent depth $r$ on that path.

Apply this observation to columns $X_j$ and $G_j$, starting at depth
$j$, where $0\le j\le d$. In the ancestor's node matrix $\mathcal R_{u|j}$,
these columns hold $x_{u|j}$ and $g_{u|j}$ by \eqref{eq:nodevectors}.
By \eqref{eq:retained}, both labels lie outside $J_r$ for $j<r\le d$,
so the two columns retain those values in $\mathcal R_u$.

For the noise column $E_j$, apply the same observation starting at depth
$j+1$, where $j<d$. In the node matrix $\mathcal R_{u|j+1}$, this column
holds $\varepsilon_{u|j+1}$ by \eqref{eq:node-incoming-noise}.
Its label belongs only to $J_{j+1}$, so the column retains this value
in $\mathcal R_u$.\qedhere
\end{proof}

We now prove the converse of
Proposition~\ref{prop:extraction}.

\begin{theorem}[Exact finite-tree interpolation]\label{thm:finite}
Fix problem parameters satisfying
\eqref{eq:problem-parameters} and an integer $b\ge2$.
A list
\[
 z=(H_0,\ldots,H_N,f_0,\ldots,f_N)
\]
belongs to $\K_b$ if and only if there exist a positive integer $n$
and a uniform $b$-ary tree instance of depth $N$ in $\R^n$
(Definition~\ref{def:tree-realization}) whose block representation
(Definition~\ref{def:block-representation}) is $z$.
\end{theorem}
\begin{proof}
Necessity follows from Proposition~\ref{prop:extraction}.
For sufficiency, take $z\in\K_b$ and form its tree reconstruction
from Definition~\ref{def:simplex-reconstruction}.

To show that the reconstruction defines a uniform-tree instance
(Definition~\ref{def:tree-realization}), we first verify the noise conditions
\eqref{eq:tree-noise} at every parent and then find one function that
interpolates the assigned values and gradients at all nodes.
Fix a parent $w$ at depth $k<N$. The $E_k$ column of
$\mathcal R_w$ is zero, since it can first appear at depth $k+1$.
Thus $\varepsilon_{wi}=D_{wi}e_{E_k}$ by \eqref{eq:treeconstruction},
and the zero sum in \eqref{eq:sibling-increments} gives
\begin{equation}\label{eq:framemean}
 \frac1b\sum_{i=1}^b\varepsilon_{wi}
 =\frac1b\left(\sum_{i=1}^b D_{wi}\right)e_{E_k}=0.
\end{equation}
Each increment has Gram matrix $H_{k+1}$.
Since $E_k$ belongs only to $J_{k+1}$, the other blocks contribute
zero to its diagonal entry in $C_N$. Together with
\eqref{eq:node-gradient-norm}, this gives
\[
 \norm{\varepsilon_{wi}}^2
 =e_{E_k}^\top H_{k+1}e_{E_k}
 =e_{E_k}^\top C_Ne_{E_k},\qquad
 \norm{g_w}^2=e_{G_k}^\top C_Ne_{G_k}.
\]
Thus the noise constraint \eqref{eq:reducedsdp-noise} yields
\[
 \frac1b\sum_{i=1}^b\norm{\varepsilon_{wi}}^2
 =e_{E_k}^\top C_Ne_{E_k}
 \le\sigma_k^2+\eta_k^2e_{G_k}^\top C_Ne_{G_k}
 =\sigma_k^2+\eta_k^2\norm{g_w}^2.
\]
This verifies both noise conditions at every parent.

For interpolation, we seek one function $f\in\F_{\mu,L}$ satisfying
$f(x_u)=f_u$ and $\nabla f(x_u)=g_u$ at every node $u$.
By Theorem~\ref{thm:finite-interpolation}, it suffices to verify the
interpolation inequality for every ordered pair of nodes. Using
\eqref{eq:supportrows}, this condition is
\[
 \mathcal G_{uv}=\psi_u+\theta_v-\ip{p_u}{q_v}\ge0.
\]
We first show that $\psi_u$ and $\theta_u$ are constant across
all nodes $u$ at a fixed depth $d$.
In the present reconstruction, every node $u$ at depth $d$ has $f_u=f_d$
by \eqref{eq:nodevectors} and $\mathcal R_u^\top\mathcal R_u=C_d$
by \eqref{eq:framekernel}. Hence
\[
\begin{aligned}
 \psi_u
 &=f_u-\frac\mu2\norm{x_u}^2-\frac1{2M}\norm{q_u}^2\\
 &=f_d-\frac\mu2e_{X_d}^\top C_de_{X_d}
       -\frac1{2M}(a_d^q)^\top C_da_d^q,\\
 \theta_u
 &=\ip{p_u}{q_u}-\psi_u
 =(a_d^p)^\top C_da_d^q-\psi_u.
\end{aligned}
\]
The expression for $\psi_u$ depends only on $d$, and hence so does
the expression for $\theta_u$. By \eqref{eq:supportvalues}, their common
values at depth $d$ are $\Psi_d$ and $\Theta_d$, respectively, since
$C_d$ can replace $C_N$ in these products as in \eqref{eq:node-gradient-norm}.
Let $U_d$ be the node visited at depth $d$ on a uniformly sampled path.
Then for every node $u$ at that depth,
\[
 \psi_u=\Psi_d=\E[\psi_{U_d}],\qquad
                 \theta_u=\Theta_d=\E[\theta_{U_d}].
\]

Fix nodes $u,v$ at depths $d,d'$, let $\ell$ be their common-prefix
length, and set $m=\min(d,d')$. Write $S_\ell=S_{d,d',\ell}$ for
these fixed depths. First suppose $\ell<m$, so their paths split immediately after
their deepest shared node. To express their gap, use
$C_{\ell+1}-C_\ell=H_{\ell+1}$ in \eqref{eq:slackdefinition}:
\begin{equation}\label{eq:slackdifference}
 S_\ell-S_{\ell+1}=(a_d^p)^\top H_{\ell+1}a_{d'}^q
 \qquad(0\le\ell<\min(d,d')).
\end{equation}
Using the reconstructed inner-product formula \eqref{eq:framekernel},
the definition of $S_\ell$ in \eqref{eq:slackdefinition}, and the difference
identity \eqref{eq:slackdifference}, we obtain
\begin{equation}\label{eq:slackrecurrence}
\begin{aligned}
 \mathcal G_{uv}
 &=\psi_u+\theta_v-\ip{p_u}{q_v}\\
 &=\Psi_d+\Theta_{d'}-(a_d^p)^\top
       \left(C_\ell-\frac{H_{\ell+1}}{b-1}\right)a_{d'}^q\\
 &=S_\ell+\frac{S_\ell-S_{\ell+1}}{b-1}
   =\frac{b S_\ell-S_{\ell+1}}{b-1}\ge0.
\end{aligned}
\end{equation}
The last inequality follows from the branching constraint
\eqref{eq:reducedsdp-branching} and $b\ge2$.

If $\ell=m$, one node is an ancestor of the other, or they coincide.
In this case, \eqref{eq:framekernel} gives
$\mathcal R_u^\top\mathcal R_v=C_m$. Substituting into the gap gives
\[
 \begin{aligned}
 \mathcal G_{uv}
 &=\Psi_d+\Theta_{d'}-(a_d^p)^\top
       (\mathcal R_u^\top\mathcal R_v)a_{d'}^q\\
 &=\Psi_d+\Theta_{d'}-(a_d^p)^\top C_m a_{d'}^q=S_m,
 \end{aligned}
\]
where the last equality is \eqref{eq:slackdefinition} at
$\ell=m$. Constraint \eqref{eq:reducedsdp-terminal} gives $S_m\ge0$.
Thus $\mathcal G_{uv}\ge0$ for every ordered pair of nodes,
so Theorem~\ref{thm:finite-interpolation} gives one function $f\in\F_{\mu,L}$
satisfying $f(x_u)=f_u$ and $\nabla f(x_u)=g_u$ at every node $u$.
Together with the noise conditions, this proves that the
reconstruction defines a uniform-tree instance.

\emph{Recovering the prescribed block representation.}
For this uniform-tree instance, let $Z$ be the instance matrix in
\eqref{eq:trajectorymatrix}, whose columns are the points, gradients, and
noises along the sampled path. With $f$ the interpolating function obtained
above, we verify that the block representation equals $z$ by showing that
\begin{equation}\label{eq:tree-matching}
 \E[(\Delta_rZ)^\top\Delta_rZ]=H_r\quad(0\le r\le N),\qquad
 \E[f(x_d)]=f_d\quad(0\le d\le N).
\end{equation}
Choose a leaf $U$ uniformly at random, and let $U_r$ denote its ancestor at depth $r$.
By Lemma~\ref{lem:path-consistency}, $Z=\mathcal R_U$ along this path. Fix a node $u$ at depth $r$. If $r<N$,
\eqref{eq:reconstruction-child-average} gives
$\mathcal R_u=b^{-1}\sum_{i=1}^b\mathcal R_{ui}$.
If these children also have children, substitute
$b^{-1}\sum_{j=1}^b\mathcal R_{uij}$ for each $\mathcal R_{ui}$ in this
sum. Repeat this substitution until every term is indexed by a leaf.
Each leaf below $u$ occurs once, with one factor $1/b$ for each of the
$N-r$ edges on its path from $u$.
By Lemma~\ref{lem:path-consistency}, $\mathcal R_v$ is the value of $Z$ when the sampled leaf is $v$.
Given $U_r=u$, the leaves below $u$ are equally likely, so \eqref{eq:tree-descendant-averages}
identifies their average node matrix with $\E[Z\mid U_r=u]$. Thus
\[
 \mathcal R_u=\frac{1}{b^{N-r}}\sum_{v\in\mathcal D_N(u)}\mathcal R_v
             =\E[Z\mid U_r=u].
\]
Thus $\E_r[Z]=\mathcal R_{U_r}$ at every level $0\le r\le N$.

For $1\le r\le N$, applying this conditional-mean identity
at levels $r$ and $r-1$ gives the random increment in \eqref{eq:increments},
\[
 \Delta_r Z
 =\E_r[Z]-\E_{r-1}[Z]
 =\mathcal R_{U_r}-\mathcal R_{U_{r-1}}.
\]
If the sampled path takes the edge from $w$ to $wi$ at step
$r$, then $U_{r-1}=w$ and $U_r=wi$. On this event, \eqref{eq:treeconstruction}
gives
\[
 \Delta_r Z=\mathcal R_{wi}-\mathcal R_w=D_{wi}.
\]
The increment $D_{wi}$ can depend on the sampled edge, but
\eqref{eq:sibling-increments} gives $D_{wi}^\top D_{wi}=H_r$ for every
parent $w$ at depth $r-1$ and every child $wi$. At the root,
$\Delta_0 Z=\mathcal R_\rho$ on every path, and
$\mathcal R_\rho^\top\mathcal R_\rho=H_0$ by construction.
Thus, for each $0\le r\le N$, the Gram matrix $(\Delta_r Z)^\top\Delta_r Z$
equals the same fixed matrix $H_r$ on every path. Taking expectations gives
$\E[(\Delta_r Z)^\top\Delta_r Z]=H_r$, the first equality in
\eqref{eq:tree-matching}.
Finally, the common interpolating function satisfies
$f(x_u)=f_u=f_d$ at every depth-$d$ node by \eqref{eq:nodevectors}.
Hence $\E[f(x_d)]=f_d$. Thus the constructed tree has block representation
$z$, completing the proof of sufficiency.\qedhere
\end{proof}

\begin{remark}[Dimension of the tree instance]
To count the rows needed in the construction, choose the
factor $F$ in the proof of Lemma~\ref{lem:sibling-increments} with exactly
$\operatorname{rank}Q$ rows when factoring $Q=F^\top F$.
For $H=H_r$, the block form of $Q$ gives
$\operatorname{rank}Q=(b-1)\operatorname{rank}H_r$. Each of the $b^{r-1}$
parents at depth $r-1$ therefore uses this many rows. For the initial block,
expressing the columns of $\sqrt{H_0}$ in an orthonormal basis of their span
preserves their Gram matrix $H_0$ and uses $\operatorname{rank}H_0$ rows.
Thus the tree can be realized in dimension
\[
 n=\max\left\{1,\operatorname{rank}H_0+
 \sum_{r=1}^N b^{r-1}(b-1)\operatorname{rank}H_r\right\}.
\]
\end{remark}

\section[The stochastic interpolation theorem]{\texorpdfstring{The stochastic interpolation theorem}{The stochastic interpolation theorem}}\label{sec:comparison}
\begin{figure}[!ht]
\centering
\begin{tikzpicture}
\node[interpolation box, text width=2.25cm] (target) at (1.36,-3.22)
  {Feasible data\\$z\in\K$};
\node[interpolation box, text width=2.6cm] (finite) at (5.65,-3.22)
  {Finite-tree SDP\\$\widetilde z\in\K_b$};
\node[interpolation box, text width=2.65cm] (tree) at (9.8,-3.22)
  {Uniform $b$-ary tree\\realizing $\widetilde z$};
\node[interpolation box, text width=2.35cm] (oracle) at (14.1,-3.22)
  {Fixed oracle\\instance};
\draw[interpolation arrow] (target) -- node[above,font=\footnotesize] {approx.} (finite);
\draw[interpolation arrow] ([yshift=2.4pt]finite.east) -- node[above,font=\footnotesize]
  {exact} ([yshift=2.4pt]tree.west);
\draw[interpolation arrow] ([yshift=-2.4pt]tree.west) -- ([yshift=-2.4pt]finite.east);
\draw[interpolation arrow] (tree) -- node[above,font=\footnotesize] {approx.} (oracle);
\end{tikzpicture}
\caption{Sufficiency for approximate realizability. Proposition~\ref{prop:tree-approximation}
keeps the function values fixed and approximates each prescribed moment within
$\operatorname{tr}(C_N)/b$. By Theorem~\ref{thm:finite}, the reconstructed uniform tree
realizes the adjusted data exactly. Lemma~\ref{lem:tree-oracle}
makes arbitrarily small changes to the query points so that one fixed oracle can
reproduce the tree's noise laws.}
\label{fig:interpolation-proof}
\end{figure}
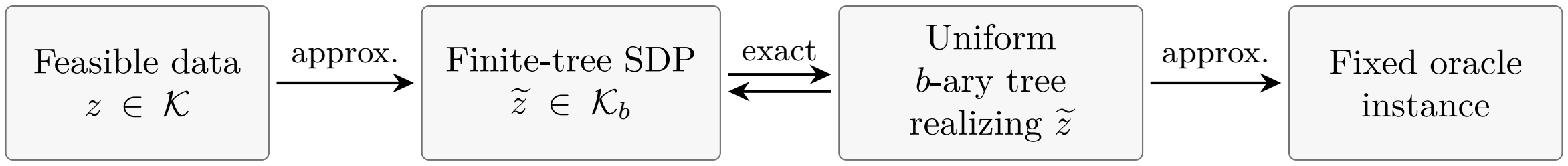

We show that
prescribed data are approximately realizable under the fixed oracle model
(Definition~\ref{def:realizability}(\ref{item:approximate-realizability}))
if and only if their block representation satisfies the interpolation SDP \eqref{eq:commonconditions}.
Starting from a feasible solution $z\in\K$, we first approximate its
moments by those of a uniform tree. We then perturb the query points so
that one fixed oracle can reproduce the noise law at each parent
(Figure~\ref{fig:interpolation-proof}).

\subsection{\texorpdfstring{Approximation by a finite tree and one oracle}{Approximation by a finite tree and one oracle}}\label{sec:recovery}
\begingroup
Fix $z=(H_0,\ldots,H_N,f_0,\ldots,f_N)\in\K$ and an integer $b\ge2$.
The stronger branching inequalities \eqref{eq:reducedsdp-branching} in $\K_b$ may exclude $z$.
We construct $\widetilde z\in\K_b$ with the same function values as $z$.
Each scalar moment computed from $\widetilde z$ by
\eqref{eq:momentmap} differs from the corresponding moment computed from
$z$ by at most $\operatorname{tr}(C_N)/b$. Theorem~\ref{thm:finite} then gives a uniform tree realizing
$\widetilde z$ exactly.

To form the new block $\widetilde H_s$, we combine a weighted
copy of $H_s$ with contributions from the later blocks $H_r$, $r>s$.
By \eqref{eq:retained}, the noise label $E_{r-1}$ belongs only to $J_r$,
so its row and column must be zero in $\widetilde H_s$. Let $\Pi$ be the
coordinate projection in $\R^J$ onto the point and gradient coordinates.
Each later block contributes a weighted copy of $\Pi H_r\Pi$, which is
$H_r$ with its noise rows and columns set to zero.

\begin{lemma}[Blocks for finite branching]\label{lem:finite-transfer}
Fix $z=(H_0,\ldots,H_N,f_0,\ldots,f_N)\in\K$ and an integer $b\ge2$.
Set $t=1/b$ and define
\begin{equation}\label{eq:finite-transfer}
\begin{aligned}
 \widetilde{H}_0&=H_0+\sum_{r=1}^N t^r\Pi H_r\Pi,\\
 \widetilde{H}_s&=(1-t)\left(H_s+\sum_{r=s+1}^N t^{r-s}\Pi H_r\Pi\right)
                 &&(1\le s\le N).
\end{aligned}
\end{equation}
Define $\widetilde{C}_\ell=\sum_{s=0}^{\ell}\widetilde{H}_s$. Then
\begin{equation}\label{eq:transfer-terminal}
 \widetilde{C}_N=(1-t)C_N+t\Pi C_N\Pi .
\end{equation}
The resulting point $\widetilde{z}=(\widetilde{H}_0,\ldots,\widetilde{H}_N,f_0,\ldots,f_N)$ belongs to $\K_b$.
\end{lemma}

\begin{proof}
Since $z\in\K$, each $H_r$ is positive semidefinite by
\eqref{eq:commonconditions-psd}, and hence so is $\Pi H_r\Pi$.
The coefficients in \eqref{eq:finite-transfer} are nonnegative, so each
$\widetilde H_s$ satisfies the positive semidefiniteness constraint
\eqref{eq:reducedsdp-psd}. It also satisfies the zero-entry constraint
\eqref{eq:reducedsdp-zeros} because $H_s$ already has the required zeros by
\eqref{eq:commonconditions-zeros}, and for $r>s$ the only labels retained
by $\Pi H_r\Pi$ are point and gradient labels in $J_r$, all of which
belong to $J_s$.

Equation~\eqref{eq:finite-transfer} gives each new block $\widetilde H_s$
as a sum of contributions from the original blocks. To compute
$\widetilde C_\ell=\sum_{s=0}^{\ell}\widetilde H_s$, fix one original block $H_r$ with $1\le r\le N$ and collect its contributions to
$\widetilde H_0,\ldots,\widetilde H_\ell$. If $r>\ell$,
only its projected part $\Pi H_r\Pi$ appears in the sum, with coefficient
$t^r$ in $\widetilde H_0$ and $(1-t)t^{r-s}$ in each $\widetilde H_s$
for $1\le s\le\ell$. These coefficients sum to
\[
 t^r+\sum_{s=1}^{\ell}\bigl(t^{r-s}-t^{r-s+1}\bigr)=t^{r-\ell}.
\]
If $r\le\ell$, the total contribution from $H_r$ to $\widetilde C_\ell$ is
\[
 \underbrace{t^r\Pi H_r\Pi}_{\text{in }\widetilde H_0}
 +\sum_{s=1}^{r-1}\underbrace{(1-t)t^{r-s}\Pi H_r\Pi}_{\text{in }\widetilde H_s}
 +\underbrace{(1-t)H_r}_{\text{in }\widetilde H_r}.
\]
Collecting the terms that multiply $\Pi H_r\Pi$ gives the coefficient
\[
 t^r+\sum_{s=1}^{r-1}(1-t)t^{r-s}
 =t^r+\sum_{s=1}^{r-1}\bigl(t^{r-s}-t^{r-s+1}\bigr)
 =t^r+(t-t^r)=t.
\]
Thus
$H_r$ contributes $(1-t)H_r+t\Pi H_r\Pi$ in total.

Summing the contributions from both cases and using $\Pi H_0\Pi=H_0$ gives
\begin{equation}\label{eq:transfer-cumulative}
 \widetilde{C}_\ell=(1-t)C_\ell+t\Pi C_\ell\Pi
       +\sum_{r=\ell+1}^N t^{r-\ell}\Pi H_r\Pi .
\end{equation}
At $\ell=N$ this is \eqref{eq:transfer-terminal}.

To verify the noise bound \eqref{eq:reducedsdp-noise}, observe
from \eqref{eq:transfer-terminal} that the transfer multiplies each noise
second moment $C_N[E_k,E_k]$ by $1-t$ and leaves the corresponding gradient
second moment $C_N[G_k,G_k]$ unchanged. Thus the left-hand side of the bound
can only decrease, while its right-hand side stays fixed.

To verify the interpolation constraints
\eqref{eq:reducedsdp-terminal} and \eqref{eq:reducedsdp-branching}, we first compute
the change in slack. Fix depths $d,d'$, put $m=\min(d,d')$, and abbreviate
$S_{d,d',\ell}(\cdot)$ by $S_\ell(\cdot)$. The transfer preserves
the function values and all point and gradient entries of $C_N$, so
\eqref{eq:supportvalues} gives the same $\Psi_d$ and $\Theta_{d'}$ for $z$
and $\widetilde z$. By \eqref{eq:slackdefinition}, the common terms $\Psi_d$ and
$\Theta_{d'}$ cancel in the difference $S_\ell(\widetilde z)-S_\ell(z)$, giving
\begin{equation}\label{eq:transfer-slack-difference}
 S_\ell(\widetilde{z})-S_\ell(z)
 =-(a_d^p)^\top(\widetilde C_\ell-C_\ell)a_{d'}^q.
\end{equation}
Both $a_d^p$ and $a_{d'}^q$ have only point and gradient entries, so
$\Pi a_d^p=a_d^p$ and $\Pi a_{d'}^q=a_{d'}^q$. Since $\Pi$ is symmetric,
for any matrix $H$ with rows and columns indexed by $J$ we have
\begin{equation}\label{eq:projection-identity}
 (a_d^p)^\top\Pi H\Pi a_{d'}^q
 =(\Pi a_d^p)^\top H(\Pi a_{d'}^q)
 =(a_d^p)^\top H a_{d'}^q.
\end{equation}
Subtracting $C_\ell$ from both sides of \eqref{eq:transfer-cumulative} gives
\begin{equation}\label{eq:transfer-cumulative-difference}
 \widetilde C_\ell-C_\ell
 =t(\Pi C_\ell\Pi-C_\ell)+\sum_{r=\ell+1}^{N}t^{r-\ell}\Pi H_r\Pi.
\end{equation}
Multiply this equality on the left by $(a_d^p)^\top$ and on
the right by $a_{d'}^q$. By \eqref{eq:projection-identity} with $H=C_\ell$,
the contributions from $\Pi C_\ell\Pi$ and $C_\ell$ cancel.
Applying the same identity with $H=H_r$, each projected block $\Pi H_r\Pi$
contributes $c_r=(a_d^p)^\top H_r a_{d'}^q$.
If $r>d$, the rows of $H_r$ indexed by $X_d,G_d$, the only rows used by
$a_d^p$, are zero. If $r>d'$, the columns indexed by $X_{d'},G_{d'}$,
the only columns used by $a_{d'}^q$, are zero. Hence $c_r=0$ whenever
$r>m$. Substituting into \eqref{eq:transfer-slack-difference} gives
\begin{equation}\label{eq:transferred-slack}
 S_\ell(\widetilde{z})=S_\ell(z)-\sum_{r=\ell+1}^{m}t^{r-\ell}c_r.
\end{equation}
At $\ell=m$, the sum is empty, so $S_m(\widetilde{z})=S_m(z)\ge0$,
verifying \eqref{eq:reducedsdp-terminal}. For $\ell<m$, the branching
inequality \eqref{eq:reducedsdp-branching} requires
$S_\ell(\widetilde{z})\ge tS_{\ell+1}(\widetilde{z})$, since $t=1/b$. Applying \eqref{eq:transferred-slack} at levels $\ell$ and $\ell+1$ gives
\[
\begin{aligned}
 S_\ell(\widetilde{z})
 &=S_\ell(z)-tc_{\ell+1}-\sum_{r=\ell+2}^{m}t^{r-\ell}c_r,\\
 tS_{\ell+1}(\widetilde{z})
 &=tS_{\ell+1}(z)-\sum_{r=\ell+2}^{m}t^{r-\ell}c_r.
\end{aligned}
\]
The two sums cancel when we subtract the second line from the first.
Since $C_{\ell+1}=C_\ell+H_{\ell+1}$, the slack definition
\eqref{eq:slackdefinition} gives $S_{\ell+1}(z)=S_\ell(z)-c_{\ell+1}$. Hence
\begin{equation}\label{eq:transfer-branching-gap}
 S_\ell(\widetilde{z})-tS_{\ell+1}(\widetilde{z})
 =S_\ell(z)-t\bigl(c_{\ell+1}+S_{\ell+1}(z)\bigr)
 =(1-t)S_\ell(z)\ge0.
\end{equation}
The last inequality holds because $1-t=1-1/b>0$ and
$z\in\K$ implies $S_\ell(z)\ge0$ by \eqref{eq:commonconditions-interpolation}.
Rearranging \eqref{eq:transfer-branching-gap} gives
$S_\ell(\widetilde{z})\ge tS_{\ell+1}(\widetilde{z})$ for every $0\le\ell<m$.
Since $t=1/b$, $\widetilde{z}$ satisfies the branching constraint \eqref{eq:reducedsdp-branching}
for every ordered depth pair $d,d'$. Thus $\widetilde{z}\in\K_b$.
\end{proof}

We now bound the change in the moments of the reconstructed tree.

\begin{proposition}[Approximation by a uniform-tree instance]\label{prop:tree-approximation}
For $z\in\K$ and an integer $b\ge2$, let $\widetilde{z}$ be the point
in $\K_b$ constructed from $z$ in Lemma~\ref{lem:finite-transfer}. The tree reconstruction of
$\widetilde{z}$ gives a uniform-tree instance with function value $f_d$ at every
depth-$d$ node. Each prescribed moment of the tree differs from the corresponding
moment of $z$ in \eqref{eq:momentmap}
by at most $\operatorname{tr}(C_N)/b$.
\end{proposition}
\begin{proof}
By Theorem~\ref{thm:finite}, the reconstructed tree instance has block
representation $\widetilde{z}$. We compare its moments with those of $z$
row by row in \eqref{eq:momentmap}.
The first row gives the point--point, point--gradient, and gradient--gradient
moments. The second gives the noise second moments and the noise--point and
noise--gradient moments.

Let $a,a'$ be point or gradient labels. Since $\Pi$ preserves these coordinates,
$(\Pi C_\ell\Pi)[a,a']=C_\ell[a,a']$ and $(\Pi H_r\Pi)[a,a']=H_r[a,a']$.
Thus the first term on the right of \eqref{eq:transfer-cumulative-difference}
vanishes at entry $[a,a']$, leaving
\[
 (\widetilde C_\ell-C_\ell)[a,a']
 =\sum_{r>\ell}t^{r-\ell}H_r[a,a'].
\]
Since $t=1/b$, the absolute value is bounded by
\[
 t\sum_{r>\ell}|H_r[a,a']|
 \le t\sqrt{C_N[a,a]C_N[a',a']}
 \le t\,\operatorname{tr}(C_N).
\]
The first inequality follows from positive semidefiniteness of each $H_r$
and Cauchy--Schwarz. The last inequality holds because the diagonal entries
of $C_N$ are nonnegative and sum to $\operatorname{tr}(C_N)$.

By the second row of \eqref{eq:momentmap}, the same prescribed noise moment
has value $H_{k+1}[E_k,a]$ in $z$ and $\widetilde H_{k+1}[E_k,a]$ in
$\widetilde z$, where $a=E_k$ or $a\in\{X_d,G_d\}$ with $k<d\le N$.
Each projected block $\Pi H_r\Pi$ in \eqref{eq:finite-transfer} has a zero
$E_k$ row, so $\widetilde H_{k+1}[E_k,a]=(1-t)H_{k+1}[E_k,a]$. Hence
\[
 \bigl|\widetilde H_{k+1}[E_k,a]-H_{k+1}[E_k,a]\bigr|
 =t\,|H_{k+1}[E_k,a]|
 \le t\,\operatorname{tr}(C_N),
\]
where the last step uses $|H_{k+1}[E_k,a]|\le\operatorname{tr}(H_{k+1})
\le\operatorname{tr}(C_N)$ since each block is positive semidefinite.
\end{proof}
\endgroup

\begingroup
Proposition~\ref{prop:tree-approximation} gives a uniform-tree instance, which satisfies the
history-dependent noise model. To obtain a fixed-oracle instance, we must
account for parents at the same depth that have the same query point but
different outgoing noise laws. We add one coordinate whose value
distinguishes the nodes, so a single oracle can reproduce each parent's
noise law while changing the prescribed data arbitrarily little.

\begin{lemma}[Realizing a finite tree by one oracle]\label{lem:tree-oracle}
For every uniform-tree instance in $\R^n$ and every $\tau>0$, there
exists a fixed-oracle instance
in $\R^{n+1}$ with the same
noise moments \eqref{eq:prescribed-noise-moments}.
At each depth, the expected function values of the two instances differ by at most
$\mu\tau^2/2$.
For every admissible $d,d',\ell$, their corresponding
$m^{xx}_{d,d'\mid\ell}$, $m^{xg}_{d,d'\mid\ell}$, and
$m^{gg}_{d,d'\mid\ell}$ moments differ by at most $\tau^2$, $\mu\tau^2$, and
$\mu^2\tau^2$, respectively.
\end{lemma}
\begin{proof}
Assign each node $u$ a distinct $s_u\in(0,\tau)$ and replace $x_u$ by
$(x_u,s_u)$. The function $f^\tau(x,s)=f(x)+\mu s^2/2$ belongs to
$\F_{\mu,L}$ since the added coordinate has curvature $\mu\le L$.
Use a constant seed and the tree's independent uniform child indices
$I_1,\ldots,I_N$, with sample $\xi_k=(k,I_{k+1})$ at call $k$.
At the query $(x_w,s_w)$ of a depth-$k$ parent, $s_w$ identifies $w$
and the sampled index $i$ selects its child $wi$. The true gradient at this
query is $(g_w,\mu s_w)$. The oracle adds the tree noise $\varepsilon_{wi}$
in the original coordinates and zero in the new coordinate, so it returns
\[
 G^\tau((x_w,s_w),(k,i))=(g_w,\mu s_w)+(\varepsilon_{wi},0).
\]
At every other query for that call it returns the exact gradient.
This defines one measurable map, since for each $(k,i)$ it differs from
$\nabla f^\tau$ at only finitely many points. At $w$, \eqref{eq:tree-noise} gives
zero mean and the
second-moment bound in \eqref{eq:oracle-moments}, since
$\norm{g_w}\le\norm{(g_w,\mu s_w)}$.

It remains to compare the moments of this oracle instance with those of the tree.
Let $U_d$ be the sampled node at depth $d$ and write $s_d=s_{U_d}$.
The first $\ell$ oracle samples reveal exactly the first $\ell$ child indices,
so $\E_\ell$ averages over the same continuations in both instances.
Write $x_d^\tau$ and $g_{d'}^\tau$ for the point and gradient in the oracle instance. Their conditional means are
\[
 \E_\ell[x_d^\tau]=(\E_\ell[x_d],\E_\ell[s_d]),\qquad
 \E_\ell[g_{d'}^\tau]=(\E_\ell[g_{d'}],\mu\E_\ell[s_{d'}]).
\]
Their inner product equals the original inner product plus the product of the
last coordinates. Hence the increase in the point--gradient moment
in \eqref{eq:prescribed-point-gradient-moments} is
\[
 \mu\,\E\big[(\E_\ell[s_d])(\E_\ell[s_{d'}])\big]\le\mu\tau^2,
\]
since $0<s_u<\tau$ at every node and conditional averaging preserves these bounds. For two points
the same product has coefficient $1$, and for two gradients it has
coefficient $\mu^2$, giving the bounds $\tau^2$ and $\mu^2\tau^2$.

At node $u$ the function value increases by $\mu s_u^2/2$, so its
expected increase at any depth is at most $\mu\tau^2/2$. Each noise
vector has the form $(\varepsilon_{wi},0)$, so its squared norm and its
inner products with points and gradients are unchanged. This preserves
all the noise moments in \eqref{eq:prescribed-noise-moments}.
\end{proof}
\endgroup

\subsection[Characterization of approximate realizability]{\texorpdfstring{Characterization of approximate realizability}{Characterization of approximate realizability}}\label{sec:finish}
Section~\ref{sec:general} showed that the block representation of every
fixed-oracle instance is feasible for the SDP \eqref{eq:commonconditions}.
Proposition~\ref{prop:tree-approximation} approximates the moments of a
feasible solution by those of a uniform tree. Lemma~\ref{lem:tree-oracle}
then approximates the tree data by a fixed-oracle instance. Together they
give the converse to arbitrary accuracy.

\begin{theorem}[An SDP for approximate stochastic interpolation]
\label{thm:interpolation}\label{thm:main}
Fix problem parameters satisfying
\eqref{eq:problem-parameters}, and prescribe interpolation data as in
Definition~\ref{def:prescribed-data}. Form the unique matrices
$H_r\in\mathbb S^{J}$, $0\le r\le N$, from these data using
Lemma~\ref{lem:moment-recovery}, and write
$z=(H_0,\ldots,H_N,f_0,\ldots,f_N)$. The following two statements are
equivalent.

\medskip
\noindent\textbf{(i)}
The prescribed data are approximately realizable by an instance of the
fixed oracle model, in the sense of Definition~\ref{def:realizability}(\ref{item:approximate-realizability}).

\medskip
\noindent\textbf{(ii)}
$z\in\K$, where $\K$ is the feasible set of \eqref{eq:commonconditions}.
\end{theorem}
\begin{proof}
\begingroup
Identify the blocks and function values with the prescribed data by
\eqref{eq:momentmap}. By Definition~\ref{def:realizability}(\ref{item:approximate-realizability}),
\textbf{(i)} means that the data belong to $\overline{\mathscr R}$.
Let $y\in\overline{\mathscr R}$
and choose a sequence of fixed-oracle instances whose data converge to $y$.
By Proposition~\ref{prop:general-extraction}, the block representation of each
instance in this sequence belongs to $\K$.
By Lemma~\ref{lem:moment-recovery}, the blocks are recovered linearly from
the moments and hence converge to the blocks of $y$. The function values
converge as coordinates of the data. Since the affine constraints and the
positive semidefinite constraints in \eqref{eq:commonconditions} are closed,
the limiting block representation belongs to $\K$. Thus
$\overline{\mathscr R}\subseteq\K$.

Conversely, fix $z\in\K$. For each $b\ge2$,
Proposition~\ref{prop:tree-approximation} constructs a point
$\widetilde z_b\in\K_b$ whose prescribed data converge to those of $z$
as $b\to\infty$. By Theorem~\ref{thm:finite}, every point of $\K_b$ is
the block representation of a uniform-tree instance. Applying
Lemma~\ref{lem:tree-oracle} to each such tree and letting $\tau\downarrow0$
gives $\K_b\subseteq\overline{\mathscr R}$. In particular, each
$\widetilde z_b$ belongs to $\overline{\mathscr R}$. Since this set is
closed, it also contains the limit $z$, which proves the converse.
\par\endgroup
\end{proof}

The proof also shows how finite trees enter the characterization. In the
space of prescribed values and moments, the data from finite uniform trees
and the data from fixed-oracle instances both have closure $\K$. Thus
\begin{equation}\label{eq:theorem}
 \overline{\mathscr R}
       =\K
       =\overline{\bigcup_{b\ge2}\K_b}.
\end{equation}

\begin{remark}[Why the closure is necessary]
Already for two oracle calls, $\K$ contains data that no fixed-oracle
instance realizes exactly. Take $N=2$, $\mu=0$, $L=1$, and
$(f_0,f_1,f_2)=(0,0,1)$. Set $H_0=0$ and set all entries of $H_1,H_2$
to zero except on the rows and columns $(X_2,G_2)$, where their respective
submatrices are
\[
 \begin{pmatrix}0&0\\0&1\end{pmatrix},
 \qquad
 \begin{pmatrix}4&2\\2&1\end{pmatrix}.
\]
Both blocks are positive semidefinite, have the required zero pattern, and
give zero noise moments. Equation~\eqref{eq:supportvalues} gives
$\Psi_d=\Theta_d=0$ at every depth. By \eqref{eq:slackdefinition}, the
slacks with $d=d'=2$ are $S_{2,2,\ell}(z)=C_\ell[G_2,G_2]-C_\ell[X_2,G_2]$,
which gives $0,1,0$ at levels $\ell=0,1,2$, respectively. All other slacks
vanish, so these data satisfy \eqref{eq:commonconditions}.

Suppose a fixed-oracle instance realized the data exactly. By
\eqref{eq:processblocks}, $C_0=0$ gives $\E_0[x_2]=\E_0[g_2]=0$ almost
surely. Thus $p(x_2)=x_2-g_2$ and $q(x_2)=g_2$ both have mean zero.
Draw two independent copies $X,Y$ of the terminal point $x_2$, and denote
their interpolation gap in \eqref{eq:supportidentity} by $\mathcal G(X,Y)$.
Independence gives
\[
 \E[\mathcal G(X,Y)]
 =\Psi_2+\Theta_2-\ip{\E[p(X)]}{\E[q(Y)]}=0.
\]
The gap is nonnegative and continuous. If it were positive at any pair of
points in the support of $x_2$, independent draws in neighborhoods of
those points would give a positive gap with positive probability. Hence
the gap vanishes on every pair in that support.

Now draw two terminal points $X',Y'$ using the same seed and first sample,
but independent second samples. Both points still lie in the support of
$x_2$ almost surely, so their gap is zero. Given the first-call history
$\mathcal A_1$, the two points are independent and each has the conditional
law of $x_2$. Averaging their gap therefore gives
\[
 0=\E[\mathcal G(X',Y')]
 =\Psi_2+\Theta_2-\E\ip{\E_1[p(x_2)]}{\E_1[q(x_2)]}
 =S_{2,2,1}(z)
\]
by \eqref{eq:slack-expectation}, contradicting $S_{2,2,1}(z)=1$. Thus
$\mathscr R\subsetneq\overline{\mathscr R}=\K$ for these parameters.
\end{remark}

\section{Application to stochastic gradient descent}\label{sec:sgd-application}
We illustrate how to use the interpolation SDP to analyze a
prescribed algorithm. Fix deterministic stepsizes $\alpha_k$ and an initial radius $R\ge0$. Normalize the objective by $f(0)=0$ and $\nabla f(0)=0$.
Start SGD at a deterministic point $x_0$ with $\norm{x_0}\le R$.
At call $k$, the fixed oracle of Definition~\ref{def:oracle-realization} returns $G(x_k,\xi_k)$ using the fresh sample $\xi_k$, and SGD takes the step
\[
 x_{k+1}=x_k-\alpha_kG(x_k,\xi_k),\qquad 0\le k<N .
\]
With $0$ a minimizer and $f(0)=0$, the expected final objective gap is $\E f(x_N)$.
We seek its supremum over all finite dimensions, admissible functions and fixed oracles, and deterministic starting points satisfying the radius bound.

To express the update in the interpolation SDP, write $G(x_k,\xi_k)=\nabla f(x_k)+\varepsilon_k$.
Let $v_k=e_{X_{k+1}}-e_{X_k}+\alpha_k(e_{G_k}+e_{E_k})$.
Multiplying the instance matrix $Z$ by $v_k$ gives the update residual
\[
 Zv_k=x_{k+1}-x_k+\alpha_k\bigl(\nabla f(x_k)+\varepsilon_k\bigr).
\]
By \eqref{eq:processblocks}, $v_k^\top C_Nv_k=\E\norm{Zv_k}^2$. Thus $v_k^\top C_Nv_k$ is zero exactly when the SGD update
holds almost surely at call $k$.
The two inequalities for interpolating with the minimizer triple $(0,0,0)$
are $\psi(x)\ge0$ and $\theta(x)\ge0$
because the minimizer triple has zero coordinates in \eqref{eq:supportcoordinates}, and \eqref{eq:supportrows} applies to the query and the minimizer in both orders.
Their expected values at depth $d$ are $\Psi_d$ and $\Theta_d$ in \eqref{eq:supportvalues}.
For a deterministic initial point, $H_0[X_0,X_0]=\norm{x_0}^2$ gives the
initial-radius constraint. Since $f(0)=0$ is the minimum, $f_N$ is the
expected final objective gap.

\begin{theorem}[Exact value for fixed-oracle SGD]\label{thm:sgd-application}
The worst-case expected final objective gap of SGD under the fixed oracle
model is the value of the polynomial-size SDP
\[
 \sup\bigl\{ f_N:\ z\in\K,\quad H_0[X_0,X_0]\le R^2,\quad
 \Psi_d,\Theta_d\ge0\ (0\le d\le N),\quad
 v_k^\top C_Nv_k=0\ (0\le k<N)\bigr\}.
\]
\end{theorem}
\begin{proof}
The block representation of every admissible SGD instance satisfies the displayed constraints by Proposition~\ref{prop:general-extraction}
and the identities above.
Thus the SDP value is an upper bound on the worst-case expected gap.

Conversely, fix a feasible solution $z$. We seek fixed-oracle instances on which SGD follows its updates exactly and its expected final gap approaches $f_N$, the objective value of $z$.
For each integer $b\ge2$, Proposition~\ref{prop:tree-approximation} gives a uniform
tree with the prescribed function values and cumulative matrix
$\widetilde C_N=(1-1/b)C_N+\Pi C_N\Pi/b$ by \eqref{eq:transfer-terminal}.
This tree supplies history-dependent noise. For interpolation, Lemma~\ref{lem:tree-oracle} perturbs the tree points so that one fixed oracle can distinguish them.
Here SGD determines the next query, which may differ from every tree point at that depth.
We use the tree to specify a fixed oracle at every query and show that SGD started at the root finishes close to a leaf.

We first verify that the root satisfies the initial-radius bound and that we can include the minimizer triple $(0,0,0)$ when interpolating the tree's node data.
The projection
$\Pi$ retains the point and gradient columns.
For any two point or gradient labels $a,a'$, we have $\Pi e_a=e_a$ and $\Pi e_{a'}=e_{a'}$, so
\[
 \widetilde C_N[a,a']=(1-1/b)C_N[a,a']+C_N[a,a']/b=C_N[a,a'].
\]
On any path through a node $u$ of depth $d$, the leaf matrix contains $x_u$ and $g_u$
in columns $X_d$ and $G_d$ by Lemma~\ref{lem:path-consistency}, and its Gram matrix is
$\widetilde C_N$ by \eqref{eq:framekernel}. At the root this gives
\[
 \norm{x_\rho}^2=\widetilde C_N[X_0,X_0]=C_N[X_0,X_0]=H_0[X_0,X_0]\le R^2,
\]
since the $X_0$ column vanishes in every $H_r$ with $r>0$ by \eqref{eq:retained}.
At each depth-$d$ node, the three inner products $\norm{x_u}^2$, $\ip{x_u}{g_u}$,
and $\norm{g_u}^2$ are therefore the corresponding entries of $C_N$.
Together with $f_u=f_d$, these are all the data used to compute $\psi_u$ and
$\theta_u$ in \eqref{eq:supportcoordinates}. Substituting them gives
$\psi_u=\Psi_d\ge0$ and $\theta_u=\Theta_d\ge0$ by \eqref{eq:supportvalues}
and feasibility of $z$. These are precisely the two interpolation inequalities
between $u$ and $(0,0,0)$, one for each order in \eqref{eq:supportrows}.
We may therefore include the minimizer triple when interpolating the tree.
Theorem~\ref{thm:finite-interpolation} then gives one interpolating function $f\in\F_{\mu,L}$ with $f(0)=0$ and $\nabla f(0)=0$.
The vector $v_k$ also uses the noise column $E_k$, which $\Pi$ removes. The SDP imposes $v_k^\top C_Nv_k=0$, whereas the squared update residual on the tree is computed with $\widetilde C_N$ and can be positive.
Every leaf has value $f_N$, so it suffices to construct a fixed oracle for which each final SGD iterate is close to some leaf.

\emph{How closely does the tree follow SGD?}
Fix an edge $w\to wi$ at call $k$ and choose any leaf $u$ whose path from the root contains this edge.
Its node matrix satisfies $\mathcal R_u^\top\mathcal R_u=\widetilde C_N$ by \eqref{eq:framekernel}.
By Lemma~\ref{lem:path-consistency}, the columns $X_k,X_{k+1},G_k,E_k$ of $\mathcal R_u$
are $x_w,x_{wi},g_w,\varepsilon_{wi}$, respectively.
Thus the SGD update residual on the edge $w\to wi$ is
\[
 \mathcal R_u v_k=x_{wi}-\bigl[x_w-\alpha_k(\nabla f(x_w)+\varepsilon_{wi})\bigr].
\]
Its norm is
$\rho_{k,b}=(v_k^\top\widetilde C_Nv_k)^{1/2}$.
For fixed $z$, \eqref{eq:transfer-terminal} gives $\widetilde C_N\to C_N$ as $b\to\infty$.
Thus $\rho_{k,b}\to0$ at every call because $v_k^\top C_Nv_k=0$.

\emph{A fixed oracle from the nearest tree node.}
Starting from the feasible SDP solution $z$, we now construct a fixed oracle for which SGD has expected final objective gap arbitrarily close to $f_N$, the objective value of $z$.
Before running SGD, we specify the oracle for every call $k$ and every query $y$.
A parent $w$ supplies the possible errors $\varepsilon_{w1},\ldots,\varepsilon_{wb}$ at $x_w$.
To use them at a query $y$, we first normalize them by the noise scale at $x_w$, then multiply the normalized vectors by the noise scale at $y$.
Let $r_k(x)=(\sigma_k^2+\eta_k^2\norm{\nabla f(x)}^2)^{1/2}$.
When $r_k(x_w)>0$, define the normalized noise vectors by $h_{wi}=\varepsilon_{wi}/r_k(x_w)$.
If $r_k(x_w)=0$, set $h_{wi}=0$. The error used at $y$ for outcome $i$ will be $r_k(y)h_{wi}$.

To bound each $h_{wi}$, choose a leaf whose path contains the edge $w\to wi$.
By Lemma~\ref{lem:path-consistency}, its node matrix has $\varepsilon_{wi}$ in column $E_k$.
Every leaf has the same Gram matrix $\widetilde C_N$ by \eqref{eq:framekernel}, so every child of $w$ gives the same squared norm $\widetilde C_N[E_k,E_k]$.
Thus each squared norm equals the average bounded in \eqref{eq:tree-noise}, giving
\[
 \norm{\varepsilon_{wi}}^2
 =\frac1b\sum_{j=1}^b\norm{\varepsilon_{wj}}^2
 \le r_k(x_w)^2 \qquad (1\le i\le b).
\]
When $r_k(x_w)>0$, dividing by the common scale gives $\norm{h_{wi}}\le1$ and preserves the zero average of the errors.
When $r_k(x_w)=0$, the bound forces every $\varepsilon_{wi}$ to vanish.
In both cases $\varepsilon_{wi}=r_k(x_w)h_{wi}$ and the normalized vectors average to zero.

Fix an ordering of the depth-$k$ parents and assign each $y$ to the first parent $w$ minimizing $\norm{y-x_w}$.
This fixes the list at $y$ even if two parents have the same point or are equally far from $y$. At call $k$ draw a fresh sample $(k,i)$ with $i$ uniform on $\{1,\ldots,b\}$, and set
\[
 G(y,(k,i))=\nabla f(y)+r_k(y)h_{wi}.
\]
For each query $y$, the noise $r_k(y)h_{wi}$ has mean zero and expected squared norm at most $r_k(y)^2$ under the uniform draw of $i$, as required by \eqref{eq:oracle-moments}. This is one measurable map as in Definition~\ref{def:oracle-realization}. For each $k$ the nearest node is selected by finitely many comparisons of continuous distances, and the sample specifies $k$ and $i$.

\emph{Distance of the SGD iterates to the tree.}
Start SGD at $y_0=x_\rho$ and put $\delta_k=\min_{|u|=k}\norm{y_k-x_u}$.
Suppose the oracle selects parent $w$ at the current iterate $y_k$ and draws child index $i$.
We want to bound the distance from the next SGD iterate $y_{k+1}$ to the point $x_{wi}$ assigned to that child by the tree.
For this comparison, let $\widehat{x}_{wi}$ be the point that one SGD step would reach if it started at $x_w$ and used the noise $\varepsilon_{wi}$ on that edge.
Since $\varepsilon_{wi}=r_k(x_w)h_{wi}$, the actual iterate and this comparison point use the same normalized vector $h_{wi}$. Thus
\[
\begin{aligned}
 y_{k+1}&=y_k-\alpha_k\bigl(\nabla f(y_k)+r_k(y_k)h_{wi}\bigr),\\
 \widehat{x}_{wi}&=x_w-\alpha_k\bigl(\nabla f(x_w)+r_k(x_w)h_{wi}\bigr).
\end{aligned}
\]
The difference $x_{wi}-\widehat{x}_{wi}$ is exactly the update residual computed above for the edge $w\to wi$, so $\norm{\widehat{x}_{wi}-x_{wi}}=\rho_{k,b}$. It remains to bound the effect of starting the step at $y_k$ instead of $x_w$.
Subtracting the two updates gives
\[
 y_{k+1}-\widehat{x}_{wi}=(y_k-x_w)-\alpha_k\bigl(\nabla f(y_k)-\nabla f(x_w)\bigr)
       -\alpha_k\bigl(r_k(y_k)-r_k(x_w)\bigr)h_{wi}.
\]
The first difference has norm $\delta_k$ because $w$ is a nearest parent, and the gradient difference has norm at most $L\delta_k$.
For the noise scales, apply the reverse triangle inequality to $r_k(x)=\norm{(\sigma_k,\eta_k\nabla f(x))}$ to obtain
\[
\begin{aligned}
 |r_k(y_k)-r_k(x_w)|
 &\le \norm{(\sigma_k,\eta_k\nabla f(y_k))-(\sigma_k,\eta_k\nabla f(x_w))}\\
 &=\eta_k\norm{\nabla f(y_k)-\nabla f(x_w)}\le\eta_k L\delta_k.
\end{aligned}
\]
Let $\gamma=\max_{0\le j<N}\bigl(1+|\alpha_j|L(1+\eta_j)\bigr)$.
Taking norms in the difference of the two SGD steps and using $\norm{h_{wi}}\le1$, we obtain
\[
\begin{aligned}
 \norm{y_{k+1}-\widehat{x}_{wi}}
 &\le \delta_k+|\alpha_k|\,\norm{\nabla f(y_k)-\nabla f(x_w)}\\
 &\qquad +|\alpha_k|\,|r_k(y_k)-r_k(x_w)|\,\norm{h_{wi}}\\
 &\le \delta_k+|\alpha_k|L\delta_k+|\alpha_k|\eta_k L\delta_k\\
 &\le\gamma\delta_k.
\end{aligned}
\]
The tree child $wi$ is one of the nodes at depth $k+1$, and its point $x_{wi}$ is at distance $\rho_{k,b}$ from $\widehat{x}_{wi}$. Hence
\[
\begin{aligned}
 \delta_{k+1}
 &\le \norm{y_{k+1}-x_{wi}}\\
 &\le \norm{y_{k+1}-\widehat{x}_{wi}}+\norm{\widehat{x}_{wi}-x_{wi}}\\
 &\le \gamma\delta_k+\rho_{k,b}.
\end{aligned}
\]
Here $\delta_0=0$.
An SGD step can amplify the distance already accumulated and add a new residual $\rho_{k,b}$.
The residual at call $k$ is amplified by at most $\gamma$ at each of the remaining $N-1-k$ steps.
Iterating the recurrence from $\delta_0=0$ gives
\[
 \delta_N
 \le \sum_{k=0}^{N-1} \gamma^{N-1-k}\rho_{k,b}
 \le \left(\sum_{j=0}^{N-1} \gamma^j\right)\max_{0\le k<N}\rho_{k,b}.
\]
For fixed $N$, the geometric sum is independent of $b$.
Each of the $N$ residuals tends to zero as $b\to\infty$, so their maximum tends to zero.
Thus $\delta_N\to0$ uniformly over all draws.
Choose a leaf $u$ nearest to $y_N$, so $\norm{y_N-x_u}=\delta_N$. At that leaf,
$f(x_u)=f_N$ and $\norm{\nabla f(x_u)}^2=C_N[G_N,G_N]$ by \eqref{eq:node-gradient-norm}
and \eqref{eq:transfer-terminal}.
By $L$-smoothness and Cauchy--Schwarz,
\[
 |f(y_N)-f_N|\le \norm{\nabla f(x_u)}\,\delta_N+\tfrac L2\delta_N^2
 =\sqrt{C_N[G_N,G_N]}\,\delta_N+\tfrac L2\delta_N^2.
\]
The right-hand side tends to zero uniformly, so the expected final gap of fixed-oracle SGD tends to $f_N$.
Thus the worst-case gap is at least $f_N$ for each feasible $z$.
Taking the supremum over $z$ gives the reverse inequality.
\end{proof}

Adding the SGD update equations to the interpolation SDP gives an upper bound on the worst-case expected final gap.
To obtain the matching lower bound, we use the interpolation tree to define a fixed oracle at the points SGD actually queries.
The tree satisfies the updates only approximately, but its update residuals control how far the SGD iterates can move from the tree.
As those residuals vanish, the expected final gap approaches the objective value of the chosen feasible solution.

\section{Conclusion}\label{sec:conclusion}
Our stochastic interpolation theorem provides a framework for studying the
worst-case performance of first-order methods that use noisy gradients.
For smooth convex or strongly convex objectives, it gives an SDP whose feasible solutions describe exactly the expected function values
and moments that one objective function and one fixed stochastic oracle
can reproduce to arbitrary accuracy. The size of the SDP grows polynomially with the
number $N$ of oracle calls. It uses $N+1$ positive semidefinite matrix
variables, the largest of order $2N+2$, and $O(N^3)$ scalar inequalities.
As an illustration, we incorporate the update equations of SGD with
deterministic stepsizes into the interpolation SDP and obtain the exact
worst-case expected final objective gap under the same fixed oracle model.

\paragraph{Funding.}
Yuyuan Ouyang was supported in part by the Air Force Office of Scientific Research
under grant FA9550-25-1-0278.
This work was supported in part by OpenAI API credits provided by Clemson
University and administered by Clemson University Research Computing and Data
(RCD).

\paragraph{Use of generative AI.}
We directed the research from the formulation of the stochastic interpolation problem
through the development of its solution. We used generative AI tools to refine definitions,
develop and check proof arguments, and draft and revise the manuscript.
We take full responsibility for the mathematical results and their presentation.

\clearpage
\appendix
\section{Proof of the growth and integrability bounds}\label{app:growth-integrability}
\begin{proof}[Proof of Lemma~\ref{lem:supportbounds}]
The gradient and the transformed vectors $p(x),q(x)$ grow at most linearly
in $\norm x$, while $f(x)$ and the transformed scalars $\psi(x),\theta(x)$
grow at most quadratically. Since $\E\norm X^2<\infty$, these bounds
give the required integrability. We first show that there is a finite constant $c_f$ such that, for every $x\in\R^n$,
\begin{equation}\label{eq:supportbounds}
 \norm{p(x)}+\norm{q(x)}\le c_f(1+\norm x),\qquad
 |\psi(x)|+|\theta(x)|\le c_f(1+\norm x^2).
\end{equation}
Put $a=\norm{\nabla f(0)}$. Since the gradient is $L$-Lipschitz,
\begin{equation}\label{eq:objective-gradient-growth}
 \norm{\nabla f(x)}
 \le\norm{\nabla f(0)}+\norm{\nabla f(x)-\nabla f(0)}
 \le a+L\norm x.
\end{equation}
Applying the fundamental theorem of calculus along the segment
$t\mapsto tx$, $0\le t\le1$, gives
\[
 f(x)-f(0)=\int_0^1\ip{\nabla f(tx)}{x}\,dt.
\]
Cauchy--Schwarz and the gradient bound at $tx$ therefore yield
\begin{equation}\label{eq:objective-value-growth}
 \begin{aligned}
 |f(x)-f(0)|
 &\le\int_0^1\norm{\nabla f(tx)}\norm x\,dt\\
 &\le\int_0^1(a+Lt\norm x)\norm x\,dt
 =a\norm x+\frac L2\norm x^2.
 \end{aligned}
\end{equation}
Consequently, $|f(x)|\le |f(0)|+a\norm x+\frac L2\norm x^2$.
The definitions $q(x)=\nabla f(x)-\mu x$ and
$p(x)=x-q(x)/M$, with $M=L-\mu>0$, give
\[
 \begin{aligned}
 \norm{q(x)}&\le a+(L+\mu)\norm x,\\
 \norm{p(x)}&\le\norm x+\frac{\norm{q(x)}}M
 \le\frac aM+\left(1+\frac{L+\mu}{M}\right)\norm x.
 \end{aligned}
\]
Adding these inequalities proves the linear-growth bound in
\eqref{eq:supportbounds} for a sufficiently large constant $c_f$.
For the scalar quantities, recall from \eqref{eq:supportcoordinates} that
\[
 r(x)=\frac\mu2\norm x^2+\frac{\norm{q(x)}^2}{2M},\qquad
 \psi(x)=f(x)-r(x),\qquad
 \theta(x)=\ip{x}{\nabla f(x)}-f(x)-r(x).
\]
Since $\norm{q(x)}^2\le 2a^2+2(L+\mu)^2\norm x^2$, we have
\[
 0\le r(x)\le\frac{a^2}M+
 \left(\frac\mu2+\frac{(L+\mu)^2}M\right)\norm x^2.
\]
The triangle inequality and Cauchy--Schwarz now give
\[
 \begin{aligned}
 |\psi(x)|+|\theta(x)|
 &\le 2|f(x)|+2r(x)+\norm x\norm{\nabla f(x)}\\
 &\le 2|f(0)|+3a\norm x+2L\norm x^2+2r(x).
 \end{aligned}
\]
Substituting the bound on $r(x)$ and using
$\norm x\le(1+\norm x^2)/2$ proves the quadratic-growth bound in
\eqref{eq:supportbounds}, increasing $c_f$ if necessary.
In particular, if a random point $X$ satisfies $\E\norm X^2<\infty$,
then $(1+\norm X)^2\le2(1+\norm X^2)$ and
\eqref{eq:supportbounds} give
\[
 \begin{aligned}
 \E\norm{p(X)}^2+\E\norm{q(X)}^2
 &\le 2c_f^2(1+\E\norm X^2)<\infty,\\
 \E|\psi(X)|+\E|\theta(X)|
 &\le c_f(1+\E\norm X^2)<\infty.
 \end{aligned}
\]
Thus $p(X),q(X)$ are square integrable, and $\psi(X),\theta(X)$ are
integrable. The growth bounds \eqref{eq:objective-gradient-growth} and \eqref{eq:objective-value-growth} also give
$\E\norm{\nabla f(X)}^2<\infty$ and $\E|f(X)|<\infty$.
\end{proof}


\clearpage
\begin{thebibliography}{99}
\bibitem{DT}
Y. Drori and M. Teboulle.
Performance of first-order methods for smooth convex minimization:
a novel approach. \emph{Mathematical Programming} 145 (2014), 451--482.
\href{https://doi.org/10.1007/s10107-013-0653-0}{doi:10.1007/s10107-013-0653-0}.
\url{https://arxiv.org/abs/1206.3209}.

\bibitem{TB}
A. Taylor and F. Bach.
Stochastic first-order methods: non-asymptotic and computer-aided analyses
via potential functions. \emph{PMLR} 99 (2019), 2934--2992.
\url{https://proceedings.mlr.press/v99/taylor19a.html}.

\bibitem{BZZ}
L. Bai, Y. Zeng, and B. Zhou.
Generalization of Silver Stepsize Schedule to Stochastic Optimization.
arXiv:2511.21917v1, November 26, 2025.
\url{https://arxiv.org/html/2511.21917v1}.

\bibitem{GS}
{
B. Grimmer and Q. Shen.
Exact Theory and Optimal Stepsizes for Stochastic Gradient Descent in
Smooth Convex Minimization. arXiv:2610.42048v1, October 30, 2026.
\url{https://arxiv.org/html/2610.42048v1}.\par}

\bibitem{RCH5}
A. Rubbens, S. Colla, and J. M. Hendrickx.
Computer-aided analyses of stochastic first-order methods, via interpolation
conditions for stochastic optimization. arXiv:2507.05466v5, January 2, 2026.
\url{https://arxiv.org/html/2507.05466v5}.

\bibitem{RCH1}
A. Rubbens, S. Colla, and J. M. Hendrickx.
Same title, dated arXiv:2507.05466v1, July 7, 2025.
\url{https://arxiv.org/html/2507.05466v1}.

\bibitem{HSR}
{
B. Hu, P. Seiler, and A. Rantzer.
A Unified Analysis of Stochastic Optimization Methods Using Jump System
Theory and Quadratic Constraints. \emph{PMLR} 65 (2017), 1157--1189.
\url{https://proceedings.mlr.press/v65/hu17b.html}.\par}

\bibitem{GSE}
{
D. Gramlich, C. W. Scherer, and C. Ebenbauer.
Stochastic Gradient Descent with Momentum: Analysis and Synthesis via
Integral Quadratic Constraints. arXiv:2608.06915v1, August 7, 2026.
\url{https://arxiv.org/abs/2608.06915v1}.\par}

\bibitem{CH}
S. Colla and J. M. Hendrickx.
Exploiting agent symmetries for performance analysis of distributed
optimization methods. \emph{Open Journal of Mathematical Optimization}
7 (2026), article 1.
\href{https://doi.org/10.5802/ojmo.49}{doi:10.5802/ojmo.49}.
\url{https://arxiv.org/abs/2403.11724v2}.

\bibitem{GP}
S. Gribling and S. Polak. Mutually unbiased bases: polynomial optimization
and symmetry. \emph{Quantum} 8 (2024), 1318.
\href{https://doi.org/10.22331/q-2024-04-30-1318}{doi:10.22331/q-2024-04-30-1318}.
\url{https://arxiv.org/abs/2111.05698v5}.

\bibitem{THG}
A. B. Taylor, J. M. Hendrickx, and F. Glineur.
Smooth strongly convex interpolation and exact worst-case performance of
first-order methods. \emph{Mathematical Programming} 161 (2017), 307--345.
\href{https://doi.org/10.1007/s10107-016-1009-3}{doi:10.1007/s10107-016-1009-3}.
\url{https://arxiv.org/html/1502.05666v6}.
\bibitem{Kallenberg}
{
O. Kallenberg. Conditioning and Disintegration.
In \emph{Foundations of Modern Probability}, 3rd ed., Springer, 2021,
pp.~163--183.
\href{https://doi.org/10.1007/978-3-030-61871-1_9}{doi:10.1007/978-3-030-61871-1\_9}.\par}

\bibitem{PP}
T. Pennanen and A.-P. Perkki\"o.
Duality in convex stochastic optimization.
\emph{Mathematical Programming} 215 (2026), 145--191.
\href{https://doi.org/10.1007/s10107-025-02216-1}{doi:10.1007/s10107-025-02216-1}.
\bibitem{Vallentin}
F. Vallentin. Symmetry in semidefinite programs.
\emph{Linear Algebra and its Applications} 430 (2009), 360--369.
\url{https://arxiv.org/abs/0706.4233v3}.
\bibitem{Hicks}
D. G. Hicks, T. P. Speed, M. Yassin, and S. M. Russell.
Maps of variability in cell lineage trees.
\emph{PLOS Computational Biology} 15(2) (2019), e1006745.
\href{https://doi.org/10.1371/journal.pcbi.1006745}{doi:10.1371/journal.pcbi.1006745}.
\end{thebibliography}
\end{document}